\documentclass[11pt]{amsart}
\usepackage{amssymb}
\usepackage{amscd}
\usepackage{amsmath}
\usepackage{comment}
\usepackage{color}
\usepackage[dvipsnames]{xcolor}
\usepackage{url}
\usepackage[hidelinks]{hyperref}

\usepackage{float,graphicx,mathtools} 
\usepackage{array} 

\newcommand{\R}{\mathcal R}

\newcommand{\HH}{\mathcal H}
\newcommand{\M}{\mathcal M}

\newcommand{\CC}{\mathbb C}

\newcommand{\N}{\mathcal N}
\newcommand{\K}{\mathcal K}
\newcommand{\A}{\mathcal A}

\newcommand{\Y}{\mathbf Y}
\newcommand{\Z}{\mathbf Z}
\newcommand{\ran}{\operatorname{ran}}

\newcommand{\dom}{\operatorname{dom}}

\newcommand{\clran}{\overline{\operatorname{ran}}}

\newcommand{\Xab}{X_{\alpha,\beta}}
\newcommand{\Span}{\operatorname{span}}

\numberwithin{equation}{section}

\theoremstyle{plain}
\newtheorem{thm}{Theorem}[section]
\newtheorem{prop}[thm]{Proposition}
\newtheorem{lema}[thm]{Lemma}
\newtheorem{cor}[thm]{Corollary}

\theoremstyle{remark}
\newtheorem{obs}[thm]{\textbf{Remark}}
\newtheorem{ex}[thm]{\textbf{Example}}
\newtheorem{Def}[thm]{\textbf{Definition}}

\begin{document}
	
\title[Common invariant subspaces for pairs of idempotents]{Common invariant subspaces for pairs of idempotents}

\author{Maximiliano Contino}
\address{Maximiliano Contino\newline
	Departamento de Matemáticas, \newline
	CUNEF Universidad, \newline Calle Almansa 101, 28040\newline
	Madrid, Spain}
\email{maximiliano.contino@cunef.edu}

\author{Eva A. Gallardo-Guti\'{e}rrez}
\address{Eva A. Gallardo-Guti\'errez\newline
	Departamento de An\'alisis Matem\'atico y Matem\'atica Aplicada,\newline
	Facultad de Ciencias Matem\'aticas,
	\newline Universidad Complutense de
	Madrid, \newline
	Plaza de Ciencias 3, 28040 Madrid, Spain
	\newline
	and Instituto de Ciencias Matem\'aticas ICMAT (CSIC-UAM-UC3M-UCM),
	\newline Madrid, Spain } \email{eva.gallardo@mat.ucm.es}
	
	\date{}

\thanks{This work is partially supported by the Spanish Plan Nacional I+D grant PID2025-169474NB-C21; by the Spanish Ministry of Science and Innovation through the ``Severo Ochoa Programme for Centres of Excellence in R\&D'' (CEX2023-001347); and by CONICET (PIP 11220200102127CO).}


\begin{abstract}
We study common invariant subspaces for pairs consisting of an orthogonal projection $P$ and an idempotent $Q$ on an infinite-dimensional complex separable Hilbert space. We characterize their existence in terms of the invariant subspaces of $\alpha P+\beta Q$, with $\alpha\beta\neq0$, that are not in generic position with respect to $\ran P$. For pairs without common invariant subspaces, we obtain classifications up to simultaneous quasisimilarity and simultaneous similarity in terms of the compression $PQ|_{\ran P}$ and certain operator ranges. We apply the symbol calculus for algebras generated by two idempotents to describe the spectra of the elements of the algebra generated by such pairs, and obtain analogous spectral criteria for pairs of quadratic operators. Using a transitive quasinilpotent operator on $\ell^2$, obtained from a recent construction, we realize all possible finite spectra of $\alpha P+\beta Q$ for pairs without common invariant subspaces and answer a question of Radjavi and Rosenthal concerning pairs with quasinilpotent commutator.
\end{abstract}

	\maketitle

\section{Introduction}
The study of common invariant subspaces for pairs of projections, that is, of idempotent bounded linear operators \(P\) satisfying \(P^2=P\), arises naturally in Operator Theory, both because of its intrinsic geometric structure and because of its connection with the Invariant Subspace Problem.
Indeed, in the seventies, Nordgren, Radjavi, and Rosenthal~\cite{NRR} proved that every bounded linear operator on an infinite-dimensional, complex, separable Hilbert space $\mathcal{H}$ has a nontrivial closed invariant subspace if and only if every pair of projections has a \emph{common} nontrivial closed invariant subspace.
In contrast, a classical result by Davis \cite{Davis1955} implies that three selfadjoint projections may fail to possess a common nontrivial closed invariant subspace.

In 1988, Nordgren, Radjabalipour, Radjavi and Rosenthal \cite{Nordgren1988} extended this equivalence by proving that every bounded linear operator on $\mathcal{H}$ has a nontrivial closed invariant subspace if and only if every pair of operators satisfying a given pair of quadratic equations has a common nontrivial closed invariant subspace. They also showed that there exists a pair of operators satisfying a cubic and a quadratic equation which generate the algebra of all operators as a strongly closed algebra.

In 1998, Allan and Zem\'anek~\cite{AllanZemanek} studied common invariant subspaces for pairs of projections, showing that, on finite-dimensional complex vector spaces, every pair of projections has a common invariant subspace of dimension \(1\) or \(2\). They extended their geometric approach to Hilbert spaces, proving that every projection has a nontrivial closed \emph{reducing} subspace and that every pair of selfadjoint projections admits a common invariant subspace, as already observed by Halmos \cite[p.~386]{Halmos}. In a different direction, Bernik and Radjavi \cite{BernikRadjavi} extended the equivalence of Nordgren, Radjavi and Rosenthal to essentially selfadjoint operators and pairs of essentially selfadjoint projections. Thus the remaining difficulty lies in genuinely non-selfadjoint configurations.

These results contrast sharply with the theorem of Davis mentioned above, and suggest that the invariant-subspace structure of a pair of projections is governed by how their ranges and kernels intersect. More explicitly, the invariant subspaces of a single projection are completely understood: if \(P\) is a projection on \(\mathcal H\), every closed \(P\)-invariant subspace \(\N\) splits as
\[
\N=(\N\cap\ran P)\dotplus(\N\cap\ker P),
\]
where $\dotplus$ denotes the direct sum of subspaces, see \cite[Proposition~3]{AllanZemanek}.

As in the proof of \cite[Theorem~1]{BernikRadjavi}, replacing $P$ and $Q$ by $SPS^{-1}$ and $SQS^{-1}$ for a suitable invertible operator $S$, which does not affect the existence of common invariant subspaces, one may assume that one of the projections is orthogonal; see also \cite[Proposition~3.1]{XuYanLi} and \cite[Corollary~2.2]{BalaGhoshSarkar}.
Thus the Invariant Subspace Problem is equivalent to the following question:

\begin{quote}
	Does every pair \((P,Q)\), where \(P\) is an orthogonal projection and \(Q\) is a projection on an infinite-dimensional complex separable Hilbert space, admit a common nontrivial closed invariant subspace?
\end{quote}

A recent preprint \cite{ClaudeISP} gives a construction of a transitive operator on $\ell^2$, that is, an operator without nontrivial closed invariant subspaces. In view of this construction, it is natural to ask which pairs admit a common nontrivial closed invariant subspace, and to describe those that do not. The quasinilpotent form of the Invariant Subspace Problem had also been reformulated by Tcaciuc through rank-one perturbations \cite{Tcaciuc}, and by Bala, Ghosh and Sarkar \cite{BalaGhoshSarkar} by means of pairs of projections with quasinilpotent commutator; see also \cite{RadjaviRosenthal2002}, where a pair of projections on $\ell_1$ with quasinilpotent commutator and without common nontrivial invariant subspaces is given.

Motivated by such a question, the aim of the present work is to study common invariant subspaces for pairs $(P,Q)$ consisting of an orthogonal projection $P$ and an arbitrary projection $Q$ in $\mathcal{H}$, through the linear combinations
\[
X_{\alpha,\beta}=\alpha P+\beta Q,\qquad \alpha, \beta\in\CC\setminus\{0\},
\]
and the compressions $A:=PQ|_{\ran P}$ and $D:=(I-P)Q|_{\ker P}$. A common invariant subspace $\M$ may satisfy $\ran P\subseteq\M$, and then it gives no invariant subspace of the compression $A$. Thus, although every nontrivial closed invariant subspace of $A$ yields a common one (Theorem~\ref{thm:compression}), the transitivity of $A$ does not exclude common invariant subspaces. In this regard, we observe that the criterion of \cite[Corollary~6]{AllanZemanek}, formulated in terms of $A$, may fail without an additional assumption (Example~\ref{ex:AZ}), and we show that it holds under a density condition on the off-diagonal block of $Q$ (see Proposition~\ref{prop:AZ-density}).

In Section~\ref{sec 2} we identify the class of invariant subspaces $\M$ such that $\M$ and $\M^\perp$ intersect trivially both $\ran P$ and $\ker P$; in the terminology of Halmos \cite{Halmos}, $\M$ and $\ran P$ are in \emph{generic position}. We show that $P$ and $Q$ have a common nontrivial closed invariant subspace if and only if $X_{\alpha,\beta}$ has a nontrivial closed invariant subspace which is not in generic position with respect to $\ran P$ (Theorem~\ref{thm:per-pair-extreme}). We also obtain an analogous criterion in terms of the geometry determined by $Q$ and $Q^*$ (Theorem~\ref{thm:characterization-Q-Qstar}). This provides a \emph{geometric} reformulation of the Invariant Subspace Problem, and isolates the genuinely difficult case in the search for common invariant subspaces. We then classify the pairs without common invariant subspaces up to simultaneous quasisimilarity and simultaneous similarity, that is, by means of quasiaffinities or invertible operators intertwining both projections simultaneously. For such pairs the compression $A$ is transitive, and two pairs are simultaneously quasisimilar if and only if their compressions are quasisimilar (Theorem~\ref{thm:canonical-form} and Corollary~\ref{cor:simultaneous-quasisimilarity}). Thus, while \cite{NRR} relates the existence of transitive operators to that of pairs without common invariant subspaces, we obtain a correspondence between their quasisimilarity classes. Up to simultaneous similarity, these pairs are parametrized by $A$ and an operator range invariant under $A$ (Theorem~\ref{thm:operator-ranges} and Proposition~\ref{prop:operator-ranges-realization}). When $0,1\notin\sigma(A)$, this operator range is the whole space and the result is contained in the similarity models of Wang and Wu \cite{WangWu}; for pairs without common invariant subspaces, no spectral assumption is needed.

In Section~\ref{sec:spectral}, we use that \((P-Q)^2\) is a quadratic polynomial in \(X_{\alpha,\beta}\), so that spectral information about \(X_{\alpha,\beta}\) transfers to the central operator of the pair. If $\sigma(X_{\alpha,\beta})$ is finite, a pair without common invariant subspaces has $\sigma(X_{\alpha,\beta})=\{(\alpha+\beta)/2\}$ or $\sigma(X_{\alpha,\beta})=\{\lambda,\alpha+\beta-\lambda\}$, and its compressions are scalar translates of transitive quasinilpotent operators (Theorems~\ref{thm:finite-spectrum-summary} and~\ref{thm:localization}). Both configurations occur (Corollary~\ref{cor:configurations-occur}), and there is a pair without common invariant subspaces for which both $P-Q$ and $PQ-QP$ are quasinilpotent (Corollary~\ref{cor:RR-answer}); this answers a question of Radjavi and Rosenthal \cite{RadjaviRosenthal2002}.

In Section~\ref{sec4:central}, writing $\Y:=I-(P-Q)^2$, we show that every element $f(P,Q)$ of the algebra generated by $P$ and $Q$ satisfies a quadratic identity with coefficients in $\CC[\Y]$, using the classical representation of this algebra by $2\times2$ matrices over a commutative algebra \cite{RochSilbermann,BottcherSpitkovsky}. For pairs without common invariant subspaces, we describe the spectrum of every $f(P,Q)$ in terms of $\sigma(\Y)$ (Theorem~\ref{thm:exact-spectrum}). This is deduced from the symbol calculus of Roch, Silbermann, Gohberg and Krupnik \cite[Theorem~6.1]{BottcherSpitkovsky}, once we know that $\sigma(\Y)$ is connected and that a one-point spectrum of $X_{\alpha,\beta}$ different from $\{(\alpha+\beta)/2\}$ forces the pair to be trivial (Proposition~\ref{prop:noncritical-singleton-structure}). Finally, in Section~\ref{sec 5} we show that the same approach extends naturally to pairs of quadratic operators.

The existence of a transitive quasinilpotent operator used in the examples on Hilbert spaces follows from \cite{ClaudeISP}, as observed in \cite{Badea,Nayak} (see Lemma~\ref{lem:quasinilpotent-transitive}). The characterizations, the classifications and the spectral criteria obtained below are independent of this construction.

We close this section by introducing the notation and presenting several preliminary results that will serve as the basic tools for the remainder of the paper.

\subsection{Preliminaries}
Throughout this work, $\HH$ denotes an infinite-dimensional complex separable Hilbert space and $L(\HH)$ the algebra of bounded linear operators on $\HH$. By a \emph{projection} we mean an idempotent $Q\in L(\HH)$, and a projection $P$ is \emph{orthogonal} if $P=P^*$. For \(T,S\in L(\HH)\), we write \([T,S]:=TS-ST\) for their commutator.
For a closed subspace $\M\subseteq\HH$, we write $\M^\perp$ for its orthogonal complement and $P_\M$ for the orthogonal projection onto $\M$. The symbols $\M\oplus\N$ and $\M\dotplus\N$ denote, respectively, the orthogonal and the (algebraic) direct sum of subspaces; the latter need not be closed. If $\N\subseteq\M$ are closed subspaces, we write $\M\ominus\N:=\M\cap\N^\perp$. A closed subspace is \emph{trivial} if it is either $\{0\}$ or $\HH$. An operator is \emph{transitive} if it has no nontrivial closed invariant subspace.

For Hilbert spaces $\HH_1,\HH_2,\K_1,\K_2$ and operators $T_1\in L(\HH_1,\K_1)$ and $T_2\in L(\HH_2,\K_2)$, we write $T_1\oplus T_2\in L(\HH_1\oplus\HH_2,\K_1\oplus\K_2)$ for the operator $(x_1,x_2)\mapsto(T_1x_1,T_2x_2)$.

The notion of generic position for pairs of closed subspaces goes back to Dixmier \cite{Dixmier1948}, and was named and systematically used by Halmos \cite{Halmos}; it isolates the nondegenerate case by excluding the four canonical intersections of the subspaces and their orthogonal complements.
Following \cite{AllanZemanek}, we say that two projections $P,Q\in L(\HH)$ are in \emph{general position} if
\begin{equation} \label{def:general-position}
\ran P\cap\ran Q
=\ran P\cap\ker Q
=\ker P\cap\ran Q
=\ker P\cap\ker Q
=\{0\}.
\end{equation}
Recall that, for every projection $P$, $\HH=\ran P\dotplus\ker P$, although the summands need not be orthogonal.
By \cite[Lemma~1]{AllanZemanek}, if $P$ and $Q$ are not in general position, then they admit a common nontrivial closed invariant subspace. The converse is false; see \cite[Theorem~2 and Example~8]{AllanZemanek}.

The following observation shows that, under the general position assumption, the associated compressions are injective, and have dense range whenever $P$ and $Q^*$ are in general position.

\begin{prop}\label{obs:gp-injective-dense}
Let $P$ be an orthogonal projection and $Q$ a projection in $\HH$ in general position. Then
\[
PQ|_{\ran P}\in L(\ran P)
\quad\text{and}\quad
(I-P)Q|_{(\ran P)^\perp}\in L((\ran P)^\perp)
\]
are injective. If, in addition, $P$ and $Q^*$ are in general position, then both operators have dense range.
\end{prop}

\begin{proof}
If $x\in\ran P$ satisfies $PQx=0$, then $Qx\in\ran Q\cap(\ran P)^\perp=\{0\}$, so $x\in\ran P\cap\ker Q=\{0\}$, proving injectivity. For density, let $y\in\ran P$ satisfy
$y\perp\ran(PQ|_{\ran P})$. Then $0=\langle PQx,y\rangle=\langle x,Q^*y\rangle$ for every $x\in\ran P$, and hence $Q^*y\in\ran Q^*\cap(\ran P)^\perp=\{0\}$. Therefore $y\in\ran P\cap\ker Q^*=\{0\}$, showing that $PQ|_{\ran P}$ has dense range. The proof for
$(I-P)Q|_{(\ran P)^\perp}$ is the same upon replacing $P$ by $I-P$.
\end{proof}

The next theorem, due to Nordgren, Radjavi, and Rosenthal, shows that the existence of a nontrivial invariant subspace for the compression $PQ|_{\ran P}$ guarantees a common nontrivial closed invariant subspace for $P$ and $Q$.

\begin{thm}[{see the proof of \cite[Theorem]{NRR}}]\label{thm:compression}
	Let $P,Q$ be projections in $\HH$.
	\begin{enumerate}
		\item[\rm(1)] If $\dim\ran P=1$ and $0\neq x\in\ran P$, then
		\[
		\Span\{x,(I-P)Qx\}
		\]
		is a common nontrivial closed invariant subspace of $P$ and $Q$.
		\item[\rm(2)] If $\N$ is a closed subspace such that
		\[
		\{0\}\neq\N\subsetneq\ran P
		\qquad\text{and}\qquad
		PQ(\N)\subseteq\N,
		\]
		then $\overline{\N+(I-P)Q(\N)}$ is a common nontrivial closed invariant subspace of $P$ and $Q$.
	\end{enumerate}
\end{thm}

\begin{proof}
For (2), put $\M:=\N+(I-P)Q(\N)$. Then $P(\M)=\N\subseteq\M$, and for $n\in\N$ we have $Qn=PQn+(I-P)Qn\in\M$ and $Q(I-P)Qn=Qn-QPQn\in\M$, because $PQn\in\N$. Hence $\overline{\M}$ is a nonzero closed subspace invariant under $P$ and $Q$, and $P(\overline{\M})\subseteq\overline{P(\M)}=\N\neq\ran P$, so $\overline\M\neq\HH$. The same computation, with $\N=\ran P=\Span\{x\}$, proves (1), since $\dim\Span\{x,(I-P)Qx\}\le2$.
\end{proof}

The following proposition, which follows the arguments of \cite{NRR}, will be used repeatedly throughout the paper; we include the proof for completeness.

\begin{prop}\label{prop:reduction-to-A-or-D}
	Let $P$ be an orthogonal projection and $Q$ a projection in $\HH$. Then $P$
	and $Q$ admit a common nontrivial closed invariant subspace if and only if one of the following alternatives holds:
	\begin{enumerate}
		\item[\rm(1)] $\dim\ran P=1$;
		\item[\rm(2)] $\dim(\ran P)^\perp=1$;
		\item[\rm(3)] $PQ|_{\ran P}$
		has a nontrivial closed invariant subspace of $\ran P$;
		\item[\rm(4)] $(I-P)Q|_{(\ran P)^\perp}$ has a nontrivial closed invariant subspace of $(\ran P)^\perp$.
	\end{enumerate}
\end{prop}

\begin{proof}
	Put $A:=PQ|_{\ran P}$ and $D:=(I-P)Q|_{(\ran P)^\perp}$. If $P=0$, then $D=Q$, a closed subspace is invariant under $P$ and $Q$ if and only if it is invariant under $Q$, and every projection on $\HH$ has a nontrivial closed invariant subspace; hence both sides of the equivalence hold. The case $P=I$ is analogous, with $A=Q$. Assume now that $P\notin\{0,I\}$.
	
	If $\dim\ran P=1$, the conclusion follows from Theorem~\ref{thm:compression}; the case $\dim(\ran P)^\perp=1$ is analogous, replacing $P$ by $I-P$. If $A$ has a nontrivial closed invariant subspace in $\ran P$, then Theorem~\ref{thm:compression} yields a common nontrivial closed invariant subspace for $P$ and $Q$. The same argument applies to $D$, replacing $P$ by $I-P$.
	
	Conversely, let $\M$ be a common nontrivial closed invariant subspace of $P$ and $Q$. Then 
	\begin{equation}\label{eq:M}
		\M=(\M\cap\ran P)\oplus(\M\cap(\ran P)^\perp),
	\end{equation} where $\M\cap\ran P$ is invariant under $A$ and $\M\cap(\ran P)^\perp$ is invariant under $D$. If either intersection is nontrivial in the corresponding summand, the proof is complete. Otherwise, since $\M$ is nontrivial, either $\M=\ran P$ or $\M=(\ran P)^\perp$. In the former case, $Q(\ran P)\subseteq\ran P$, so $A=Q|_{\ran P}$ is idempotent; hence either $\dim\ran P=1$, which is alternative (1), or $A$ has a nontrivial closed invariant subspace, which is alternative (3). The latter case is analogous for $D$.
\end{proof}

\begin{obs}\label{rem:compression-not-necessary}
	Let $\M$ be a common nontrivial closed invariant subspace of $P$ and $Q$, decomposed as \eqref{eq:M}. If $P$ and $Q$ are in general position, then $\M\cap\ran P$ and $\M\cap\ker P$ are both nonzero: as in the proof of \cite[Lemma~5]{AllanZemanek}, if, for instance, $\M\cap\ran P=\{0\}$, then $\M\subseteq\ker P$, and since $\M=(\M\cap\ran Q)\dotplus(\M\cap\ker Q)$, one of $\ker P\cap\ran Q$ and $\ker P\cap\ker Q$ would be nonzero. However, $\M\cap\ran P$ may coincide with $\ran P$, and then it gives no invariant subspace of $PQ|_{\ran P}$.
\end{obs}

The criterion of \cite[Corollary~6]{AllanZemanek} asserts that, if $P$ and $Q$ are projections in general position with a common nontrivial closed invariant subspace $\M$, then $PQ|_{\ran P}$ has a nontrivial closed invariant subspace. Its proof takes $\M\cap\ran P$ as such a subspace (see \cite[Lemma~5]{AllanZemanek}), and the following example shows that $\M\cap\ran P=\ran P$ may occur even if $PQ|_{\ran P}$ is transitive.

\begin{ex}\label{ex:AZ}
Let $T$ be a transitive operator on an infinite-dimensional complex Banach space $\K$, let $\lambda\in\sigma(T)$ and put $A:=T-\lambda I$. Since $\K$ is infinite-dimensional, $T$ is not a scalar multiple of $I$, so every scalar translate of $T$ is injective and has dense range, since otherwise its kernel or the closure of its range would be a nontrivial closed $T$-invariant subspace. Hence $A$ and $I-A$ are injective, and $A$ is not surjective, because it is not invertible. Choose $x_0\in\K\setminus\ran A$, and identify $x_0$ with the operator $t\mapsto tx_0$ from $\CC$ into $\K$. On $\K\oplus\K\oplus\CC$, let
\[
P:=\begin{pmatrix}I&0&0\\0&0&0\\0&0&0\end{pmatrix},
\qquad
Q:=\begin{pmatrix}A&A&x_0\\I-A&I-A&-x_0\\0&0&1\end{pmatrix}.
\]
A direct computation shows that $Q^2=Q$, and $\K\oplus\K\oplus\{0\}$ is a common nontrivial closed invariant subspace of $P$ and $Q$. If $(u,0,0)\in\ker Q$, then $Au=0$; if $(u,0,0)\in\ran Q$, then $Q(u,0,0)=(u,0,0)$ gives $(I-A)u=0$; if $(0,v,t)\in\ker Q$, then $t=0$ and $Av=0$; and if $(0,v,t)\in\ran Q$, then $Q(0,v,t)=(0,v,t)$ gives $Av+tx_0=0$, so $t=0$, because $x_0\notin\ran A$, and $Av=0$. In all cases the vector is zero, so $P$ and $Q$ are in general position. However, $PQ|_{\ran P}=A$ is transitive. Taking $T$ to be Read's transitive operator on $\ell_1$ \cite{Read1997}, this shows that the conclusion of \cite[Corollary~6]{AllanZemanek} may fail without an additional assumption, already on a Banach space, which is the setting of \cite{AllanZemanek}. On Hilbert spaces, the construction applies whenever there is a transitive operator, for instance on $\ell^2$ by \cite{ClaudeISP}.

If $\K$ is a Hilbert space, then $P$ is orthogonal and, in accordance with Proposition~\ref{prop:reduction-to-A-or-D}, the compression $(I-P)Q|_{(\ran P)^\perp}$ has the nontrivial invariant subspace $\K\oplus\{0\}$ of $(\ran P)^\perp=\K\oplus\CC$. Moreover, $Q^*(0,0,1)=(0,0,1)$, so $(0,0,1)\in\ker P\cap\ran Q^*$, and $P$ and $Q^*$ are not in general position.
\end{ex}

\begin{lema}\label{lem:no-common-structure}
Let $P$ be an orthogonal projection and $Q$ a projection in $\HH$ without a common nontrivial closed invariant subspace. Then $\ran P$ and $(\ran P)^\perp$ are infinite-dimensional, and the compressions $PQ|_{\ran P}$ and $(I-P)Q|_{(\ran P)^\perp}$ are transitive.
\end{lema}
\begin{proof}
By Proposition~\ref{prop:reduction-to-A-or-D}, none of the alternatives (1)--(4) holds. If $P=0$, then $(I-P)Q|_{(\ran P)^\perp}=Q$ and (4) would hold, since every projection has a nontrivial closed invariant subspace; hence $P\neq0$ and, similarly, $P\neq I$. Since $\dim\ran P\neq1$, and an eigenvector of $A:=PQ|_{\ran P}$ would span a nontrivial invariant subspace if $2\le\dim\ran P<\infty$, the space $\ran P$ is infinite-dimensional and $A$ is transitive. The same argument applies to $(\ran P)^\perp$ and $(I-P)Q|_{(\ran P)^\perp}$.
\end{proof}

The examples in Section~\ref{subsec:no-common} rely on a transitive quasinilpotent operator. 
The operator constructed in \cite{ClaudeISP} is a norm limit of nilpotent operators, and it was observed in \cite{Badea,Nayak} that, under a further restriction on the size of the perturbations in the construction, it is also quasinilpotent.

\begin{lema}[\cite{Badea,Nayak}]\label{lem:quasinilpotent-transitive}
There is a transitive quasinilpotent operator on $\ell^2$.
\end{lema}

\section{Common invariant subspaces and similarity of pairs} \label{sec 2}

Throughout this section, $P$ is an orthogonal projection, $Q$ is a projection in $\HH$, $\alpha,\beta\in\CC\setminus\{0\}$, and
\[
X_{\alpha,\beta}:=\alpha P+\beta Q.
\]
As we have seen in the preliminaries, the study of the common invariant subspaces of the pair $(P,Q)$ reduces to the compressions $PQ|_{\ran P}$ and $(I-P)Q|_{(\ran P)^\perp}$. The purpose of this section is to analyze these compressions through the invariant subspaces of $X_{\alpha,\beta}$, classified according to their position with respect to the orthogonal decomposition $\HH=\ran P\oplus(\ran P)^\perp$, and to describe the pairs without common invariant subspaces up to simultaneous quasisimilarity and simultaneous similarity.

We will use the identity
\begin{equation}\label{eq:key-identity}
		\alpha\beta\,(P-Q)^2=(\alpha+\beta)\Xab-\Xab^2,
\end{equation}
which holds for any pair of projections (see the proof of \cite[Corollary~4]{AllanZemanek}), as well as the block matrix representation of $P$ and $Q$ with respect to $\HH=\ran P\oplus(\ran P)^\perp$,
\begin{equation}\label{eq:block-PQ}
P=\begin{pmatrix}I&0\\0&0\end{pmatrix},
\qquad
Q=\begin{pmatrix}A&B\\C&D\end{pmatrix},
\end{equation}
where $A:=PQ|_{\ran P}$, $B:=PQ(I-P)|_{(\ran P)^\perp}$, $C:=(I-P)QP|_{\ran P}$ and $D:=(I-P)Q(I-P)|_{(\ran P)^\perp}$.
Since $Q^2=Q$, the block entries satisfy $A^2+BC=A$, $AB+BD=B$, $CA+DC=C$ and $CB+D^2=D$, that is,
\begin{equation}\label{eq:block-identities}
	BC=A(I-A),\qquad AB=B(I-D),\qquad CA=(I-D)C,\qquad CB=D(I-D),
\end{equation}
and a direct computation yields
\begin{equation}\label{eq:diag-P-Q}
(P-Q)^2=
\begin{pmatrix}
I-A&0\\
0&D
\end{pmatrix}.
\end{equation}
In particular, by \eqref{eq:key-identity}, every closed $\Xab$-invariant subspace is invariant under $(P-Q)^2=(I-A)\oplus D$.

The following notion, named by Halmos \cite[p.~381]{Halmos}, will play a central role throughout the rest of the work.

\begin{Def}\label{def:extreme}
	Let $\M$ and $\mathcal S$ be closed subspaces of $\HH$. We say that $\M$ and $\mathcal S$ are in \emph{generic position} if
	\[
	\M\cap\mathcal S
	=\M\cap\mathcal S^\perp
	=\M^\perp\cap\mathcal S
	=\M^\perp\cap\mathcal S^\perp
	=\{0\}.
	\]
If $\mathcal S=\ran P$, we say that $\M$ is in generic position with respect to $P$, or simply that $\M$ is in generic position when $P$ is clear from the context.
\end{Def}

Note that $\M$ and $\mathcal S$ are in generic position if and only if the orthogonal projections $P_\M$ and $P_{\mathcal S}$ are in general position in the sense of \eqref{def:general-position}. This is a purely geometric condition on the pair $(\M,\mathcal S)$; in what follows it will be combined with the invariance of $\M$ under $\Xab$.

\begin{obs}\label{obs:extreme}
A closed subspace $\M$ is in generic position with respect to $P$ if and only if
\[
\overline{P(\M)}=\ran P,\quad \overline{(I-P)(\M)}=(\ran P)^\perp\quad \text{and}\quad \M\cap\ran P=\M\cap(\ran P)^\perp=\{0\}.
\]
Indeed, for \(y\in\ran P\), \(y\perp P(\M)\) if and only if
\(0=\langle y,Pm\rangle=\langle y,m\rangle\) for all \(m\in\M\); thus
\(\ran P\cap P(\M)^\perp=\ran P\cap\M^\perp\), and similarly for \(I-P\).

Note that $\M$ is in generic position with respect to $P$ if and only if $\M^\perp$ is, and if and only if $\M$ is in generic position with respect to $I-P$. Moreover, if $\M$ is in generic position with respect to $P$, then $\ran P$, $(\ran P)^\perp$, $\M$ and $\M^\perp$ are infinite-dimensional. Indeed, $P|_\M$ is injective and $(I-P)(\M)$ is dense in $(\ran P)^\perp$. If $\dim\ran P<\infty$, then $\dim\M<\infty$, so $(I-P)(\M)$ is a finite-dimensional, hence closed, dense subspace of $(\ran P)^\perp$; thus $\dim\HH<\infty$, which is impossible. The same argument applies if $\dim\M<\infty$, and the cases of $(\ran P)^\perp$ and $\M^\perp$ follow by replacing $P$ by $I-P$ and $\M$ by $\M^\perp$. In particular, if $P\in\{0,I\}$, then no closed subspace is in generic position with respect to $P$, and every closed subspace in generic position with respect to $P$ is nontrivial.
\end{obs}

We first record what the invariance under $(P-Q)^2$ says about a closed subspace.

\begin{lema}\label{lem:central-invariant}
Let $\N$ be a closed subspace invariant under $(P-Q)^2$. Then
\[
A\bigl(\overline{P(\N)}\bigr)\subseteq\overline{P(\N)},\qquad A(\N\cap\ran P)\subseteq\N\cap\ran P,
\]
and
\[
D\bigl(\overline{(I-P)(\N)}\bigr)\subseteq\overline{(I-P)(\N)},\qquad D\bigl(\N\cap(\ran P)^\perp\bigr)\subseteq\N\cap(\ran P)^\perp.
\]
If, in addition, $\N$ is nontrivial, is not in generic position with respect to $P$, and
\[
\N\notin\{\ran P,(\ran P)^\perp\},
\]
then $P$ and $Q$ have a common nontrivial closed invariant subspace.
\end{lema}

\begin{proof}
By \eqref{eq:diag-P-Q}, $(P-Q)^2=(I-A)\oplus D$ commutes with $P$. Hence $P(\N)$ and $\N\cap\ran P$ are invariant under $I-A$, hence under $A$, and so is $\overline{P(\N)}$. The same argument with $I-P$ gives the assertion for $D$.

For the second part, assume, to reach a contradiction, that $P$ and $Q$ have no common nontrivial closed invariant subspace. By Proposition~\ref{prop:reduction-to-A-or-D}, neither $A$ nor $D$ has a nontrivial closed invariant subspace. Hence, by the first part,
\[
\overline{P(\N)},\ \N\cap\ran P\in\{\{0\},\ran P\}
\qquad\text{and}\qquad
\overline{(I-P)(\N)},\ \N\cap(\ran P)^\perp\in\{\{0\},(\ran P)^\perp\}.
\]
If $\N\cap\ran P=\ran P$, then for every $n\in\N$ we have $Pn\in\N$, so $(I-P)n\in\N\cap(\ran P)^\perp$; hence
\[
\N=\ran P\oplus\bigl(\N\cap(\ran P)^\perp\bigr)\in\{\ran P,\HH\}.
\]
If $\overline{P(\N)}=\{0\}$, then $\N\subseteq(\ran P)^\perp$, so $\N=\N\cap(\ran P)^\perp\in\{\{0\},(\ran P)^\perp\}$. Replacing $P$ by $I-P$, if $\N\cap(\ran P)^\perp=(\ran P)^\perp$, then $\N\in\{(\ran P)^\perp,\HH\}$, and if $\overline{(I-P)(\N)}=\{0\}$, then $\N\in\{\{0\},\ran P\}$. All these possibilities are excluded by hypothesis, since $\N$ is nontrivial and $\N\notin\{\ran P,(\ran P)^\perp\}$. Therefore
\[
\overline{P(\N)}=\ran P,\qquad \overline{(I-P)(\N)}=(\ran P)^\perp,\qquad \N\cap\ran P=\N\cap(\ran P)^\perp=\{0\},
\]
so $\N$ is in generic position by Remark~\ref{obs:extreme}, which contradicts the hypothesis.
\end{proof}

Our main result in this section characterizes the existence of common invariant subspaces for $P$ and $Q$ in terms of the invariant subspaces of $\Xab$.

\begin{thm}\label{thm:per-pair-extreme}
	Let $P$ be an orthogonal projection, $Q$ a projection in $\HH$ and $\alpha,\beta\in\CC\setminus\{0\}$. Then $P$ and $Q$ admit a common nontrivial closed invariant subspace if and only if
	\[
	\Xab(\N)\subseteq\N\quad\text{for some nontrivial closed subspace $\N$ not in generic position with respect to $P$.}
	\]
	In particular, the latter property does not depend on $\alpha$ and $\beta$.
\end{thm}

\begin{proof}
	Let $\M$ be a common nontrivial closed invariant subspace for $P$ and $Q$. Then $\M$ is invariant under $\Xab$ and, since $\M$ is $P$-invariant,
	\[
	\M=(\M\cap\ran P)\oplus\bigl(\M\cap(\ran P)^\perp\bigr).
	\]
	As $\M\neq\{0\}$, at least one of these two intersections is nonzero, so $\M$ is not in generic position.
	
	Conversely, let $\N$ be a nontrivial closed $\Xab$-invariant subspace which is not in generic position. If $\N\notin\{\ran P,(\ran P)^\perp\}$, the conclusion follows from Lemma~\ref{lem:central-invariant}, because $\N$ is invariant under $(P-Q)^2$ by \eqref{eq:key-identity}. Finally, if $\N=\ran P$ or $\N=(\ran P)^\perp$, then for every $x\in\N$,
	\[
	Qx=\beta^{-1}(\Xab x-\alpha x)\in\N\quad\text{if } \N=\ran P,
	\qquad
	Qx=\beta^{-1}\Xab x\in\N\quad\text{if } \N=(\ran P)^\perp,
	\]
	so $\N$ is a common nontrivial closed invariant subspace for $P$ and $Q$.
	
The last assertion holds because the existence of a common nontrivial closed invariant subspace does not involve $\alpha$ and $\beta$.
\end{proof}

By Theorem~\ref{thm:per-pair-extreme}, the pairs $(P,Q)$ without common nontrivial closed invariant subspaces are exactly those for which every nontrivial closed $\Xab$-invariant subspace is in generic position with respect to $P$, for some (equivalently, every) $\alpha,\beta\in\CC\setminus\{0\}$. By \cite{NRR} (see also \cite[Proposition~3.1]{XuYanLi}), such pairs exist if and only if there is a transitive operator on $\HH$. Explicit examples are given in Section~\ref{subsec:no-common}.

For such pairs, as in the proof of \cite[Theorem~1]{Halmos}, every nontrivial closed $\Xab$-invariant subspace $\M$ is of the form $\M=\{x+Tx:\ x\in P(\M)\}$, where $T(Pm):=(I-P)m$ for $m\in\M$ defines a closed, densely defined, injective operator from $\ran P$ into $(\ran P)^\perp$ with dense range. With $Q$ written as in \eqref{eq:block-PQ}, a direct computation shows that $\M$ is invariant under $\Xab$ if and only if $(A+BT)(\dom T)\subseteq\dom T$ and
\[
C+\Bigl(D-\frac{\alpha}{\beta}I\Bigr)T-TA-TBT=0\qquad\text{on }\dom T,
\]
which is an (unbounded) operator Riccati equation for $T$; see \cite{AlbeverioMakarovMotovilov,KMM2005} and \cite[Section~2.7]{Tretter}. When $T$ is bounded, that is, when $P(\M)=\ran P$, the restriction of $\Xab$ to $\M$ is transitive:

\begin{cor}\label{cor:graph-no-common}
	Let $P$ be an orthogonal projection and $Q$ a projection without a common nontrivial closed invariant subspace, let $\alpha,\beta\in\CC\setminus\{0\}$, and let $\M$ be a nontrivial closed $\Xab$-invariant subspace such that $P(\M)=\ran P$. Then $\Xab|_\M$ is transitive.
\end{cor}

\begin{proof}
	By Theorem~\ref{thm:per-pair-extreme}, $\M$ is in generic position, so $\M\cap(\ran P)^\perp=\{0\}$ and $P|_\M$ is an isomorphism from $\M$ onto $\ran P$. If $\N$ is a closed $\Xab$-invariant subspace with $\{0\}\neq\N\subsetneq\M$, then $P(\N)$ is a closed subspace of $\ran P$, because $P|_\M$ is an isomorphism; it is nonzero and proper, because $P|_\M$ is injective and $\{0\}\neq\N\subsetneq\M$. If $0\neq y\in\ran P\ominus P(\N)$, then $\langle y,n\rangle=\langle y,Pn\rangle=0$ for every $n\in\N$, so $y\in\N^\perp\cap\ran P$, and $\N$ is a nontrivial closed $\Xab$-invariant subspace which is not in generic position, contrary to Theorem~\ref{thm:per-pair-extreme}.
\end{proof}

Theorem~\ref{thm:per-pair-extreme} immediately yields a necessary condition for every nontrivial invariant subspace of $X_{\alpha,\beta}$ to be in generic position.

\begin{cor}\label{cor:all-extreme-gp}
		If every nontrivial closed $\Xab$-invariant subspace is in generic
		position with respect to $P$, then $P$ and $Q$ are in general position.
	\end{cor}

\begin{proof}
	By Theorem~\ref{thm:per-pair-extreme}, \(P\) and \(Q\) admit no common nontrivial closed invariant
	subspace, and \cite[Lemma~1]{AllanZemanek} shows that \(P\) and \(Q\)
	are in general position.
\end{proof}

A counterpart of
Theorem~\ref{thm:per-pair-extreme} is obtained by replacing the orthogonal
decomposition induced by $P$ with the geometric configuration determined
by $Q$ and $Q^*$.

\begin{thm}\label{thm:characterization-Q-Qstar}
The following statements are equivalent:
\begin{enumerate}
\item[\rm(i)] there exists a nontrivial closed $X_{\alpha,\beta}$-invariant subspace
$\M$ such that at least one of
\[
\M\cap\ker Q,\qquad
\M\cap\ran Q,\qquad
\M^\perp\cap\ker Q^*,\qquad
\M^\perp\cap\ran Q^*
\]
is nonzero;
\item[\rm(ii)] there exists a nontrivial closed $X_{\alpha,\beta}^*$-invariant subspace
$\M$ such that at least one of
\[
\M\cap\ker Q^*,\qquad
\M\cap\ran Q^*,\qquad
\M^\perp\cap\ker Q,\qquad
\M^\perp\cap\ran Q
\]
is nonzero;
\item[\rm(iii)] $P$ and $Q$ admit a common nontrivial closed invariant subspace.
\end{enumerate}
\end{thm}

\begin{proof}
A closed subspace $\M$ is $\Xab$-invariant if and only if $\M^\perp$ is $\Xab^*$-invariant, and the four subspaces in (ii) for $\M^\perp$ are the four subspaces in (i) for $\M$. Hence (i) and (ii) are equivalent, and it suffices to prove that (i) is equivalent to (iii).

Assume that $P$ and $Q$ admit a common nontrivial closed invariant
subspace $\N$. Then $\N$ is $X_{\alpha,\beta}$-invariant and, since $Q|_\N$ is idempotent,
\[
\N=(\N\cap\ker Q)\dotplus(\N\cap\ran Q).
\]
As $\N\neq\{0\}$, at least one of the two summands is nonzero, which proves (i).

Conversely, let $\M$ be as in {\rm(i)}. If $\M$ is not in generic position with respect to $P$, then {\rm(iii)} follows from Theorem~\ref{thm:per-pair-extreme}. Assume, to reach a contradiction, that $\M$ is in generic position, so that
\[
\M\cap\ran P=\M\cap(\ran P)^\perp=\M^\perp\cap\ran P=\M^\perp\cap(\ran P)^\perp=\{0\}.
\]
We show that then the four subspaces in {\rm(i)} are zero. If $m\in\M\cap\ker Q$ or $m\in\M\cap\ran Q$, then $Qm\in\{0,m\}$, so $\alpha Pm=\Xab m-\beta Qm\in\M$, that is, $Pm\in\M\cap\ran P=\{0\}$; hence $m\in\M\cap(\ran P)^\perp=\{0\}$. Since $\M^\perp$ is invariant under $\Xab^*=\bar\alpha P+\bar\beta Q^*$, the same argument with $\M^\perp$ and $Q^*$ gives $\M^\perp\cap\ker Q^*=\M^\perp\cap\ran Q^*=\{0\}$, which contradicts {\rm(i)}.
\end{proof}

When $Q$ is also orthogonal, $\ker Q^*=\ker Q=(\ran Q)^\perp$ and $\ran Q^*=\ran Q$, so condition {\rm(i)} says that $\M$ is not in generic position with respect to $Q$, and Theorem~\ref{thm:characterization-Q-Qstar} is Theorem~\ref{thm:per-pair-extreme} with the roles of $P$ and $Q$ interchanged. For a general projection $Q$, the subspaces $\ran Q$ and $\ker Q$ are not orthogonal complements of each other, and condition {\rm(i)} is not a generic position condition.

The off-diagonal blocks of $Q$ relate the two compressions. Recall that an operator is a \emph{quasiaffinity} if it is injective and has dense range, and that operators $X\in L(\HH_1)$ and $Y\in L(\HH_2)$ are \emph{quasisimilar} if there are quasiaffinities $U\in L(\HH_2,\HH_1)$ and $V\in L(\HH_1,\HH_2)$ such that $XU=UY$ and $VX=YV$.

\begin{prop}\label{prop:compressions-quasisimilar}
	Let $P$ be an orthogonal projection and $Q$ a projection in $\HH$, written as in \eqref{eq:block-PQ}, such that $P$ and $Q$, as well as $P$ and $Q^*$, are in general position. Then:
	\begin{enumerate}
		\item[\rm(1)] $A$, $I-A$, $D$, $I-D$, $B$ and $C$ are quasiaffinities, and $\ran P$ and $(\ran P)^\perp$ are infinite-dimensional; in particular, $A$ and $I-D$ are quasisimilar, via $B$ and $C$;
		\item[\rm(2)] $A$ has a nontrivial closed invariant subspace if and only if $D$ has one.
	\end{enumerate}
\end{prop}

\begin{proof}
	We use the identities \eqref{eq:block-identities}.
	
	(1) Since the four intersections in \eqref{def:general-position} are permuted when $Q$ is replaced by $I-Q$, the pairs $(P,I-Q)$ and $(P,I-Q^*)$ are also in general position. By Proposition~\ref{obs:gp-injective-dense}, applied to $(P,Q)$ and to $(P,I-Q)$, the operators $A$, $D$, $I-A=P(I-Q)|_{\ran P}$ and $I-D=(I-P)(I-Q)|_{(\ran P)^\perp}$ are quasiaffinities. Hence $BC=A(I-A)$ and $CB=D(I-D)$ are quasiaffinities, so $B$ and $C$ are injective and have dense range. If $\ran P$ were finite-dimensional, then, since $B$ maps $(\ran P)^\perp$ injectively into $\ran P$, the space $(\ran P)^\perp$ would also be finite-dimensional, and so would $\HH=\ran P\oplus(\ran P)^\perp$, which is impossible. The same argument with $C$ applies to $(\ran P)^\perp$. The last assertion follows from $AB=B(I-D)$ and $CA=(I-D)C$.
	
	(2) Let $\N$ be a nontrivial closed $D$-invariant subspace. Since $AB=B(I-D)$, the subspace $\overline{B(\N)}$ is $A$-invariant, and it is nonzero because $B$ is injective. If $\overline{B(\N)}=\ran P$, then
	\[
	\ran C\subseteq\overline{C\bigl(B(\N)\bigr)}=\overline{D(I-D)(\N)}\subseteq\N,
	\]
	which is impossible, because $C$ has dense range and $\N\neq(\ran P)^\perp$. Hence $\overline{B(\N)}$ is a nontrivial closed $A$-invariant subspace. The converse follows in the same way from $CA=(I-D)C$ and $BC=A(I-A)$, since $D$ and $I-D$ have the same invariant subspaces.
\end{proof}

The following proposition gives the precise form of \cite[Corollary~6]{AllanZemanek}, in its original Banach space setting.

\begin{prop}\label{prop:AZ-density}
	Let $P$ and $Q$ be projections in general position on a complex Banach space $\mathcal X$, and write $Q$ as in \eqref{eq:block-PQ} with respect to $\mathcal X=\ran P\dotplus\ker P$. Then $P$ and $Q$ have a common nontrivial closed invariant subspace if and only if one of the following holds:
	\begin{enumerate}
		\item[\rm(1)] $A$ has a nontrivial closed invariant subspace;
		\item[\rm(2)] $\ran C$ is not dense in $\ker P$.
	\end{enumerate}
\end{prop}

\begin{proof}
	If (1) holds, the argument of Theorem~\ref{thm:compression}(2) applies verbatim in $\mathcal X$. If (2) holds, put $\M:=\ran P\dotplus\clran C$. It is closed, being the preimage of $\clran C$ under $I-P$; it is nonzero, because $P\neq0$ by general position; and it is proper, because $\clran C\neq\ker P$. Clearly $P(\M)\subseteq\M$, and $Qx=Ax+Cx\in\M$ for $x\in\ran P$. Since $CA=(I-D)C$ by \eqref{eq:block-identities}, we have $D(\ran C)\subseteq\ran C$, so $D(\clran C)\subseteq\clran C$, and hence $Qy=PQy+Dy\in\M$ for $y\in\clran C$. Thus $\M$ is a common nontrivial closed invariant subspace.
	
	Conversely, let $\M$ be a common nontrivial closed invariant subspace. As in Remark~\ref{rem:compression-not-necessary}, $\M\cap\ran P\neq\{0\}$ by general position, and $\M\cap\ran P$ is invariant under $A$. If $\M\cap\ran P\neq\ran P$, then (1) holds. Otherwise $\ran P\subseteq\M$, so $\ran C=(I-P)Q(\ran P)\subseteq\M\cap\ker P$. Since $\M\neq\mathcal X$, we have $\M\cap\ker P\neq\ker P$, and (2) holds.
\end{proof}

In Example~\ref{ex:AZ}, $\ran C$ is not dense in $\ker P$. 

\begin{cor}\label{cor:common-iff-A}
	Let $P$ be an orthogonal projection and $Q$ a projection in $\HH$. Then $P$ and $Q$ have a common nontrivial closed invariant subspace if and only if one of the following holds:
	\begin{enumerate}
		\item[\rm(1)] $P$ and $Q$ are not in general position;
		\item[\rm(2)] $P$ and $Q^*$ are not in general position;
		\item[\rm(3)] $PQ|_{\ran P}$ has a nontrivial closed invariant subspace.
	\end{enumerate}
\end{cor}

\begin{proof}
If (1) holds, the conclusion follows from \cite[Lemma~1]{AllanZemanek}. If (2) holds, the same lemma gives a common nontrivial closed invariant subspace $\N$ of $P$ and $Q^*$, and $\N^\perp$ is a common nontrivial closed invariant subspace of $P$ and $Q$, because $P=P^*$. If (3) holds, the conclusion follows from Theorem~\ref{thm:compression}. Conversely, if $P$ and $Q$ have a common nontrivial closed invariant subspace and (1) and (2) fail, then $\ran C$ is dense by Proposition~\ref{prop:compressions-quasisimilar}(1), and (3) follows from Proposition~\ref{prop:AZ-density}.
\end{proof}

\medskip
A pair without common invariant subspaces is determined, up to quasisimilarity, by the compression $A$. For an operator $A$ on a Hilbert space $\K$, consider on $\K\oplus\K$ the projections
\begin{equation}\label{eq:model-pair}
P_0:=\begin{pmatrix}I&0\\0&0\end{pmatrix},
\qquad
Q_0:=\begin{pmatrix}A&A\\I-A&I-A\end{pmatrix};
\end{equation}
a direct computation shows that $Q_0^2=Q_0$. Its compressions are $A$ and $I-A$. The projection $Q_0$ appears in \cite[Lemma~1]{NRR}; see also \cite[Examples~1--3]{RadjaviRosenthal2002}.

Following the terminology of Wang and Wu \cite{WangWu}, we compare pairs of projections by means of operators intertwining both projections simultaneously.

\begin{Def}\label{def:simultaneous}
	Two pairs $(P,Q)$ on $\HH$ and $(P',Q')$ on $\HH'$ are \emph{simultaneously similar} if there is an invertible $W\in L(\HH,\HH')$ such that $WPW^{-1}=P'$ and $WQW^{-1}=Q'$, and \emph{simultaneously quasisimilar} if there are quasiaffinities $X\in L(\HH',\HH)$ and $Y\in L(\HH,\HH')$ such that $XP'=PX$, $XQ'=QX$, $YP=P'Y$ and $YQ=Q'Y$.
\end{Def}

\begin{thm}\label{thm:canonical-form}
Let $P$ be an orthogonal projection and $Q$ a projection in $\HH$ without a common nontrivial closed invariant subspace, write $Q$ as in \eqref{eq:block-PQ}, and let $(P_0,Q_0)$ be the pair \eqref{eq:model-pair} on $\ran P\oplus\ran P$. Then $P_0$ and $Q_0$ have no common nontrivial closed invariant subspace, and:
\begin{enumerate}
\item[\rm(1)] the operators $U:=A\oplus B\in L(\ran P\oplus(\ran P)^\perp,\ \ran P\oplus\ran P)$ and $V:=(I-A)\oplus C\in L(\ran P\oplus\ran P,\ \ran P\oplus(\ran P)^\perp)$ are quasiaffinities, and
\[
UP=P_0U,\qquad UQ=Q_0U,\qquad VP_0=PV,\qquad VQ_0=QV,
\]
so that $(P,Q)$ and $(P_0,Q_0)$ are simultaneously quasisimilar;
\item[\rm(2)] if $0,1\notin\sigma(A)$, then $(P,Q)$ and $(P_0,Q_0)$ are simultaneously similar, and $0,\pm1\notin\sigma(P-Q)$.
\end{enumerate}
\end{thm}

\begin{proof}
	Since $P$ and $Q$ have no common nontrivial closed invariant subspace, $P$ and $Q$, as well as $P$ and $Q^*$, are in general position by Corollary~\ref{cor:common-iff-A}, so $A$, $I-A$, $D$, $I-D$, $B$ and $C$ are quasiaffinities by Proposition~\ref{prop:compressions-quasisimilar}(1). By Lemma~\ref{lem:no-common-structure}, $\ran P$ is infinite-dimensional and $A$ and $I-A$ are transitive, so $P_0$ and $Q_0$ have no common nontrivial closed invariant subspace by Proposition~\ref{prop:reduction-to-A-or-D}.

(1) The operators $U$ and $V$ are quasiaffinities because their diagonal entries are. They are block diagonal, so $UP=P_0U$ and $VP_0=PV$. By \eqref{eq:block-identities}, $BC=A(I-A)$, $BD=(I-A)B$ and $DC=C(I-A)$, so
\[
UQ=\begin{pmatrix}A^2&AB\\BC&BD\end{pmatrix}=\begin{pmatrix}A^2&AB\\(I-A)A&(I-A)B\end{pmatrix}=Q_0U,
\qquad
QV=\begin{pmatrix}A(I-A)&BC\\C(I-A)&DC\end{pmatrix}=VQ_0.
\]

(2) Since $0,1\notin\sigma(A)$, the operator $BC=A(I-A)$ is invertible, so the injective operator $B$ is surjective, hence invertible, and $AB=B(I-D)$ gives $\sigma(I-D)=\sigma(A)$. By \eqref{eq:diag-P-Q}, $\sigma((P-Q)^2)=\sigma(I-A)\cup\sigma(D)=1-\sigma(A)$, which does not contain $0$ and $1$, so $0,\pm1\notin\sigma(P-Q)$. Put $W:=I\oplus A^{-1}B$. Then $WPW^{-1}=P_0$, and $WQW^{-1}=Q_0$ because $A^{-1}BC=I-A$ and $A^{-1}BDB^{-1}A=A^{-1}(I-A)A=I-A$. This is the similarity model of \cite[Lemma~2.7]{WangWu}, written in terms of the compression $A$.
\end{proof}

The assumption $0,1\notin\sigma(A)$ cannot be removed from Theorem~\ref{thm:canonical-form}(2).

\begin{ex}\label{ex:not-similar}
	Let $A$ be a transitive quasinilpotent operator on $\HH$ (Lemma~\ref{lem:quasinilpotent-transitive}), and consider on $\HH\oplus\HH$ the projections $P:=I\oplus0$ and, with respect to this decomposition,
	\[
	Q_1:=\begin{pmatrix}A&A\\I-A&I-A\end{pmatrix}
	\qquad\text{and}\qquad
	Q_2:=\begin{pmatrix}A&I\\A(I-A)&I-A\end{pmatrix}.
	\]
	Thus $(P,Q_1)$ is the pair \eqref{eq:model-pair} associated with $A$. Both pairs have the compressions $A$ and $I-A$, which are transitive, so neither of them has a common nontrivial closed invariant subspace, and $(P,Q_2)$ is simultaneously quasisimilar to $(P,Q_1)$ by Theorem~\ref{thm:canonical-form}(1). Assume that $W\in L(\HH\oplus\HH)$ is invertible, $WPW^{-1}=P$ and $WQ_1W^{-1}=Q_2$. Since $W$ and $W^{-1}$ commute with $P$, we have $W=W_1\oplus W_2$ with $W_1,W_2\in L(\HH)$ invertible, and comparing the upper right entries of $WQ_1=Q_2W$ gives $W_1A=W_2$. Hence $A=W_1^{-1}W_2$ would be invertible, which is impossible. Thus $(P,Q_1)$ and $(P,Q_2)$ are not simultaneously similar.
	
	Similarly, if $S$ is transitive and quasinilpotent and $A:=I+S$, so that $\sigma(A)=\{1\}$, then the pair $(P,Q_1)$ is not simultaneously similar to $(P,Q_3)$, where
	\[
	Q_3:=\begin{pmatrix}A&A(I-A)\\ I&I-A\end{pmatrix}:
	\]
	comparing the lower left entries of $WQ_1=Q_3W$ gives $W_2(I-A)=W_1$, so $I-A=-S$ would be invertible.
\end{ex}

\begin{cor}\label{cor:simultaneous-quasisimilarity}
	Let $(P,Q)$ on $\HH$ and $(P',Q')$ on $\HH'$ be pairs without common nontrivial closed invariant subspaces, with $P$ and $P'$ orthogonal projections, and let $A:=PQ|_{\ran P}$ and $A':=P'Q'|_{\ran P'}$. Then the pairs are simultaneously quasisimilar if and only if $A$ and $A'$ are quasisimilar.
\end{cor}

\begin{proof}
	Let $X\in L(\HH',\HH)$ be a quasiaffinity with $XP'=PX$ and $XQ'=QX$. Then $X$ maps $\ran P'$ into $\ran P$ and $\ker P'$ into $\ker P$, so $X_1:=X|_{\ran P'}\in L(\ran P',\ran P)$ is a quasiaffinity, since $\ran X_1=P(\ran X)$ is dense in $\ran P$, and comparing the upper left entries of $XQ'=QX$ gives $X_1A'=AX_1$. The same argument applies to a quasiaffinity intertwining the pairs in the opposite direction, so $A$ and $A'$ are quasisimilar.
	
	Conversely, let $L\in L(\ran P',\ran P)$ be a quasiaffinity with $LA'=AL$, and let $(P_0,Q_0)$ and $(P_0',Q_0')$ be the pairs \eqref{eq:model-pair} associated with $A$ and $A'$. Then $L\oplus L$ is a quasiaffinity intertwining $(P_0',Q_0')$ and $(P_0,Q_0)$. With $U'$ for $(P',Q')$ and $V$ for $(P,Q)$ as in Theorem~\ref{thm:canonical-form}(1), the quasiaffinity $X:=V(L\oplus L)U'$ satisfies $XP'=PX$ and $XQ'=QX$. Exchanging the roles of the two pairs gives a quasiaffinity in the opposite direction.
\end{proof}

Simultaneous similarity requires additional information. Recall that an \emph{operator range} in a Hilbert space $\HH_1$ is the range of a bounded operator from some Hilbert space into $\HH_1$ \cite{FillmoreWilliams}; operators leaving a dense operator range invariant were studied in \cite{NRRR1979}.

\begin{thm}\label{thm:operator-ranges}
	Let $P$ and $P'$ be orthogonal projections and $Q$ and $Q'$ projections in $\HH$ and $\HH'$, respectively, such that neither pair has a common nontrivial closed invariant subspace, and write $Q$ and $Q'$ as in \eqref{eq:block-PQ}.
	\begin{enumerate}
		\item[\rm(1)] $B$ is a quasiaffinity, and $C$ and $D$ are determined by $A$ and $B$: they are the unique operators such that $BC=A(I-A)$ and $B(I-D)=AB$.
		\item[\rm(2)] The pairs $(P,Q)$ and $(P',Q')$ are simultaneously similar if and only if there is an invertible $L\in L(\ran P,\ran P')$ such that $LA=A'L$ and $L(\ran B)=\ran B'$.
	\end{enumerate}
\end{thm}

\begin{proof}
	(1) By the proof of Theorem~\ref{thm:canonical-form}, $B$ is a quasiaffinity, and the identities hold by \eqref{eq:block-identities}; uniqueness follows from the injectivity of $B$.
	
(2) Assume that $W\in L(\HH,\HH')$ is invertible, $WPW^{-1}=P'$ and $WQW^{-1}=Q'$. Since $WP=P'W$ and $W^{-1}P'=PW^{-1}$, the operator $W$ maps $\ran P$ onto $\ran P'$ and $(\ran P)^\perp$ onto $(\ran P')^\perp$, so $W=L\oplus M$, where $L:=W|_{\ran P}\in L(\ran P,\ran P')$ and $M:=W|_{(\ran P)^\perp}\in L((\ran P)^\perp,(\ran P')^\perp)$ are invertible. Comparing the entries of $WQ=Q'W$ gives
\[
LA=A'L,\qquad LB=B'M,\qquad MC=C'L,\qquad MD=D'M.
\]
In particular, $L(\ran B)=B'(\ran M)=\ran B'$, because $M$ is surjective.

Conversely, let $L$ be as in (2). Then $\ran LB=L(\ran B)=\ran B'$, so, by Douglas' lemma \cite{Douglas}, there are bounded operators $M$ and $N$ such that $LB=B'M$ and $B'=LBN$. Since $B'$ and $LB$ are injective by (1), the identities $B'MN=B'$ and $LBNM=LB$ give $MN=I$ and $NM=I$, so $M$ is invertible. Moreover, by (1) and $LA=A'L$,
$B'MC=LBC=LA(I-A)=A'(I-A')L=B'C'L$ and $B'M(I-D)=LAB=A'B'M=B'(I-D')M$, so $MC=C'L$ and $MD=D'M$ by the injectivity of $B'$. Therefore $W:=L\oplus M$ is invertible and satisfies $WPW^{-1}=P'$ and $WQW^{-1}=Q'$.
\end{proof}

Thus, up to simultaneous similarity, a pair without common invariant subspaces is determined by $A$ together with the operator range $\ran B$.
 If $0,1\notin\sigma(A)$, then $BC=A(I-A)$ is invertible, so $\ran B=\ran P$; if, in addition, $A'$ is similar to $A$, then also $\ran B'=\ran P'$. Hence, in this case, $(P,Q)$ and $(P',Q')$ are simultaneously similar (compare \cite[Lemma~2.7]{WangWu}) if and only if $A$ and $A'$ are similar, in accordance with Theorem~\ref{thm:canonical-form}(2).

\bigskip
The operator ranges that occur can be described as follows.
By Theorem~\ref{thm:operator-ranges}(1) and \eqref{eq:block-identities}, the conditions $\ran A(I-A)\subseteq\ran B$ and $A(\ran B)\subseteq\ran B$ are necessary.  Conversely, let $A\in L(\HH_1)$ be transitive, with $\HH_1$ infinite-dimensional, and let $B\in L(\HH_2,\HH_1)$ be a quasiaffinity such that $\ran A(I-A)\subseteq\ran B$ and $A(\ran B)\subseteq\ran B$. By Douglas' lemma \cite{Douglas}, there are unique operators $C\in L(\HH_1,\HH_2)$ and $E\in L(\HH_2)$ such that $BC=A(I-A)$ and $BE=AB$.

\begin{prop}\label{prop:operator-ranges-realization}
	With the above notation, $Q:=\begin{psmallmatrix}A&B\\C&I-E\end{psmallmatrix}$ is a projection on $\HH_1\oplus\HH_2$, and the pair $(I\oplus0,Q)$ has no common nontrivial closed invariant subspace if and only if $C$ has dense range.
\end{prop}
\begin{proof}
	Since $B$ is injective, $BCA=ABC=BEC$ and $BCB=A(I-A)B=BE(I-E)$ give $CA=EC$ and $CB=E(I-E)$, so \eqref{eq:block-identities} holds with $D:=I-E$, and hence $Q^2=Q$. Moreover, $P:=I\oplus0$ and $Q$ are in general position: if $(x,0)\in\ran Q$ or $(x,0)\in\ker Q$, then $x\in\ker(I-A)$ or $x\in\ker A$, and these subspaces are trivial because $A$ is transitive; if $(0,y)\in\ran Q$ or $(0,y)\in\ker Q$, then $By=0$, so $y=0$. Since $A$ is transitive, the conclusion follows from Proposition~\ref{prop:AZ-density}.
\end{proof}

Endow $\R:=\ran B$ with the Hilbert space norm $\|x\|_{\R}:=\|B^{-1}x\|$. Since $B(\ran C)=\ran A(I-A)$, the condition that $C$ has dense range means that $\ran A(I-A)$ is dense in $(\R,\|\cdot\|_\R)$, and it depends only on $\R$.

\section{Spectral configurations of \texorpdfstring{$\Xab$}{X} and invariant subspaces for quasinilpotent operators}\label{sec:spectral}

We now turn to the spectral configurations of the linear combinations $X_{\alpha,\beta}=\alpha P+\beta Q$, where $\alpha,\beta\in\CC\setminus\{0\}$, from the standpoint of the common invariant subspaces of $P$ and $Q$. Unless otherwise stated, $P$ is an orthogonal projection and $Q$ a projection.

Identity \eqref{eq:key-identity} shows that the spectrum of
$X_{\alpha,\beta}$ is governed by $(P-Q)^2$. Indeed, it may be rewritten as
\begin{equation}\label{eq:PQ2-as-varphi}
(P-Q)^2=\varphi_{\alpha,\beta}(X_{\alpha,\beta}),\qquad
\varphi_{\alpha,\beta}(z)
:=\frac{(\alpha+\beta)z-z^2}{\alpha\beta},
\end{equation}
so, by the spectral mapping theorem,
$\sigma\bigl((P-Q)^2\bigr)=\varphi_{\alpha,\beta}\bigl(\sigma(X_{\alpha,\beta})\bigr)$.
The spectrum of $\Xab$ is also related to that of $PQ$, and hence to that of the compression $PQ|_{\ran P}$; see \cite[Theorem~2.2]{BarraaBenabdiBoumazgour2021} and, for orthogonal projections, \cite{Omladic1987}.

Recall from \cite[Proposition~2]{AllanZemanek} that \((P-Q)^2\) belongs to the
center of \(\operatorname{alg}(P,Q)\), the unital algebra generated by \(P\) and \(Q\).
Moreover, since \((P-Q)^2=P+Q-PQ-QP\), every bounded operator commuting with
both \(P\) and \(Q\) also commutes with \((P-Q)^2\). This makes hyperinvariant
subspaces natural in this setting.

\begin{Def}[\cite{AllanZemanek}]
	Let \(S,T\in L(\HH)\). A nontrivial closed subspace \(\N\subseteq\HH\) is \emph{hyperinvariant}
	for the pair \((S,T)\) if it is invariant under \(S\), under \(T\), and under
	every operator in \(L(\HH)\) that commutes with both \(S\) and \(T\).
\end{Def}

Spectral decompositions of central operators
produce common hyperinvariant subspaces.

\begin{lema}\label{lem:riesz-central}
Let $P$ and $Q$ be projections in $\HH$ and let \(Z\) be a central element of \(\operatorname{alg}(P,Q)\). If
\(\sigma(Z)\) is disconnected (in particular, if it is finite with more than
	one point), then \((P,Q)\) has a nontrivial closed hyperinvariant subspace.
\end{lema}

\begin{proof}
Write \(\sigma(Z)=\sigma_1\cup\sigma_2\), with
	\(\sigma_1,\sigma_2\) nonempty, closed and disjoint. The Riesz
	functional calculus \cite[Chapter~VII]{DunfordSchwartz} provides a bounded
	projection \(E_Z\), a holomorphic function of \(Z\), such that
	\(\sigma(Z|_{\ran E_Z})=\sigma_1\) and
	\(\sigma(Z|_{\ker E_Z})=\sigma_2\). Hence \(\{0\}\neq\ran E_Z\neq\HH\).

	Since $Z\in\operatorname{alg}(P,Q)$, that is, $Z$ is a linear combination of finite products of $P$ and $Q$, every operator commuting with both $P$ and $Q$ commutes with $Z$, hence with its resolvent and with $E_Z$. Moreover, since $Z$ is central in $\operatorname{alg}(P,Q)$, it commutes with $P$ and $Q$, and so does $E_Z$.
 Thus
	\(\ran E_Z\) is a nontrivial
	closed hyperinvariant subspace for the pair \((P,Q)\).
\end{proof}

\begin{Def}
Let $P$ and $Q$ be projections in $\HH$. We say that the
pair $(P,Q)$ is \emph{trivial} if
\[
(P,Q)\in\{(0,0),(I,0),(0,I),(I,I)\},
\]
and \emph{nontrivial} otherwise.
\end{Def}

 The following consequence of \cite[Theorem~7]{AllanZemanek} concerns essentially commuting pairs.

\begin{prop}\label{prop:essentially-commuting}
	Let $P$ and $Q$ be projections in $\HH$ such that $(P,Q)$ is nontrivial and $PQ-QP$ is compact. Then $(P,Q)$ has a nontrivial closed hyperinvariant subspace.
\end{prop}

\begin{proof}
	If $P$ and $Q$ are not in general position, then a nonzero intersection in \eqref{def:general-position} is a nontrivial closed hyperinvariant subspace, because $(P,Q)$ is nontrivial; see \cite[Section~4, (iii)]{AllanZemanek}. Assume that $P$ and $Q$ are in general position. Then $PQ-QP\neq0$, since otherwise $\HH$ would be the direct sum of the four intersections in \eqref{def:general-position}. Moreover, if $(P-Q)^2=\lambda I$, then $\lambda\notin\{0,1\}$ by \cite[Lemma~6]{AllanZemanek}, while $(PQ-QP)^2=(P-Q)^4-(P-Q)^2=\lambda(\lambda-1)I$ would be compact, which is impossible. Hence \cite[Theorem~7]{AllanZemanek} applies.
\end{proof}

The singleton spectrum of $X_{\alpha,\beta}$ is rigid: for a
nontrivial pair of projections, the only possible one-point spectrum of
$X_{\alpha,\beta}$ is $\{(\alpha+\beta)/2\}$.

\begin{prop}\label{prop:noncritical-singleton-structure}
Let $P$ and $Q$ be projections in $\HH$ and $\alpha,\beta\in\CC\setminus\{0\}$. If
$\sigma(X_{\alpha,\beta})=\{\rho\}$ for some
$\rho\neq(\alpha+\beta)/2$, then $P$ and $Q$ commute and $(P,Q)$ is
trivial.
\end{prop}

\begin{proof}
The operator $N:=X_{\alpha,\beta}-\rho I$ is quasinilpotent. Set
$c:=\bigl((\alpha+\beta)\rho-\rho^2\bigr)/(\alpha\beta)$.
By \eqref{eq:key-identity},
\[
(P-Q)^2-cI=\psi(N),\qquad \psi(z):=\frac{(\alpha+\beta-2\rho)z-z^2}{\alpha\beta}.
\]
Since $\rho\neq(\alpha+\beta)/2$, we have
$\psi'(0)\neq0$. Moreover,
$\sigma((P-Q)^2-cI)=\{0\}$, so the holomorphic inverse function theorem
provides a local inverse $\psi^{-1}$ of $\psi$ near $0$, and the holomorphic
functional calculus gives
$N=\psi^{-1}((P-Q)^2-cI)$.
As $(P-Q)^2$ commutes with $P$ and $Q$, so do $N$ and $X_{\alpha,\beta}=\rho I+N$. Consequently,
$0=X_{\alpha,\beta}P-PX_{\alpha,\beta}=\beta(QP-PQ)$,
so $P$ and $Q$ commute.

Since $P$ and $Q$ commute,
\[
\HH=\ran (PQ)\dotplus\ran (P(I-Q))\dotplus\ran ((I-P)Q)\dotplus\ran ((I-P)(I-Q)),
\]
where these four subspaces are $\ran P\cap\ran Q$, $\ran P\cap\ker Q$, $\ker P\cap\ran Q$ and $\ker P\cap\ker Q$,
and $X_{\alpha,\beta}$ acts on these four subspaces as $(\alpha+\beta)I$, $\alpha I$, $\beta I$ and $0$, respectively.
Since $\sigma(X_{\alpha,\beta})=\{\rho\}$, every nonzero summand must
correspond to the scalar $\rho$. As $\alpha\beta\neq0$, the only possible coincidences among
$0$, $\alpha$, $\beta$ and $\alpha+\beta$ are
$\alpha=\beta$ and $\alpha+\beta=0$, and in either case the repeated value is
$(\alpha+\beta)/2$. Because
$\rho\neq(\alpha+\beta)/2$, exactly one of the four summands is nonzero, and it equals $\HH$. Therefore $(P,Q)$ is trivial.
\end{proof}

In the following spectral configurations, the
finiteness of $\sigma(X_{\alpha,\beta})$ already guarantees the existence
of common hyperinvariant subspaces.

\begin{thm}\label{thm:finite-spectrum-summary}
Let $P$ and $Q$ be projections in $\HH$ and $\alpha,\beta\in\CC\setminus\{0\}$, and assume that
$\sigma(X_{\alpha,\beta})$ is finite. Then the pair $(P,Q)$ admits a
nontrivial closed hyperinvariant subspace whenever one of the following
conditions holds:
\begin{enumerate}
\item[\rm(1)]
$\sigma(X_{\alpha,\beta})$ contains at least three points;

\item[\rm(2)]
$\sigma(X_{\alpha,\beta})=\{\lambda_0,\lambda_1\}$, where
$\lambda_0\neq\lambda_1$ and
$\lambda_0+\lambda_1\neq\alpha+\beta$.
\end{enumerate}
\end{thm}

\begin{proof}
By \eqref{eq:PQ2-as-varphi},
$\sigma((P-Q)^2)=\varphi_{\alpha,\beta}(\sigma(X_{\alpha,\beta}))$ is
finite. Since $\varphi_{\alpha,\beta}$ is a quadratic polynomial, every
point in its range has at most two preimages. Therefore, if
$\sigma(X_{\alpha,\beta})$ contains at least three points, then
$\sigma((P-Q)^2)$ cannot be a singleton.

In case (2), the identity
$\varphi_{\alpha,\beta}(\lambda_0)=
\varphi_{\alpha,\beta}(\lambda_1)$ is equivalent to
$(\lambda_0-\lambda_1)(\alpha+\beta-\lambda_0-\lambda_1)=0$.
Since $\lambda_0\neq\lambda_1$ and
$\lambda_0+\lambda_1\neq\alpha+\beta$, the two values
$\varphi_{\alpha,\beta}(\lambda_0)$ and
$\varphi_{\alpha,\beta}(\lambda_1)$ are distinct. Hence
$\sigma((P-Q)^2)$ again has at least two points.

Thus, in either case, $\sigma((P-Q)^2)$ is disconnected, and
Lemma~\ref{lem:riesz-central} applied to the central operator
$(P-Q)^2$ yields a nontrivial closed hyperinvariant subspace.
\end{proof}

By Proposition~\ref{prop:noncritical-singleton-structure}, a singleton $\sigma(\Xab)\neq\{(\alpha+\beta)/2\}$ occurs only for trivial pairs. Hence, for nontrivial pairs, Theorem~\ref{thm:finite-spectrum-summary} leaves only two finite spectral configurations:
the symmetric two-point sets
$\{\lambda_0,\lambda_1\}$ with
$\lambda_0+\lambda_1=\alpha+\beta$, and the singleton
$\{(\alpha+\beta)/2\}$. These are the cases in which
$(P-Q)^2$ has a singleton spectrum, so the spectral
splitting argument does not apply.

 The next theorem describes the pairs without common nontrivial closed invariant subspaces in these cases: up to scalar translations, their compressions are transitive quasinilpotent operators. Regarding the existence of invariant subspaces for quasinilpotent operators, we refer to \cite{Herrero1978,JungKoPearcy2003,FoiasJungKoPearcy2004,FoiasJungKoPearcy2005} in the Hilbert space setting,
to \cite{Read1997,GallardoRead} in the Banach space setting (in the latter, a quasinilpotent operator \(S\) on \(\ell_1\) is constructed such that \(p(S)\) has no
nontrivial closed invariant subspace for every nonconstant polynomial \(p\)), and to
\cite{FoiasPearcy1974,GallardoPartingtonRodriguez2016} for operator models of quasinilpotent operators.

\begin{thm}\label{thm:localization}
Let $P$ be an orthogonal projection and $Q$ a projection in $\HH$ without a common nontrivial closed invariant subspace, and let $\alpha,\beta\in\CC\setminus\{0\}$ be such that $\sigma(\Xab)$ is finite. Then there is $c\in\CC$ such that $\sigma((P-Q)^2)=\{c\}$, the operators $A-(1-c)I$ and $D-cI$ are transitive and quasinilpotent, and one of the following holds:
\begin{enumerate}
\item[\rm(1)] $c=(\alpha+\beta)^2/(4\alpha\beta)$ and $\sigma(\Xab)=\{(\alpha+\beta)/2\}$;
\item[\rm(2)] $c\neq(\alpha+\beta)^2/(4\alpha\beta)$ and $\sigma(\Xab)=\{\lambda_0,\lambda_1\}$, where $\lambda_0\neq\lambda_1$, $\lambda_0+\lambda_1=\alpha+\beta$ and $\lambda_0\lambda_1=\alpha\beta c$.
\end{enumerate}
\end{thm}

\begin{proof}
 Since every closed subspace is invariant under a trivial pair, $(P,Q)$ is nontrivial, and a common hyperinvariant subspace is in particular a common invariant subspace. By Theorem~\ref{thm:finite-spectrum-summary} and Proposition~\ref{prop:noncritical-singleton-structure}, either $\sigma(\Xab)=\{(\alpha+\beta)/2\}$, or $\sigma(\Xab)=\{\lambda_0,\lambda_1\}$ with $\lambda_0\neq\lambda_1$ and $\lambda_0+\lambda_1=\alpha+\beta$. In the first case, \eqref{eq:PQ2-as-varphi} gives $\sigma((P-Q)^2)=\{c\}$ with $c=\varphi_{\alpha,\beta}((\alpha+\beta)/2)=(\alpha+\beta)^2/(4\alpha\beta)$. In the second case, $\varphi_{\alpha,\beta}(\lambda_0)=\varphi_{\alpha,\beta}(\lambda_1)=\lambda_0\lambda_1/(\alpha\beta)=:c$, and $c\neq(\alpha+\beta)^2/(4\alpha\beta)$, because $z^2-(\alpha+\beta)z+\alpha\beta c$ has the two distinct roots $\lambda_0,\lambda_1$. In both cases, $(P-Q)^2=(I-A)\oplus D$ by \eqref{eq:diag-P-Q}, and both summands act on nonzero spaces by Lemma~\ref{lem:no-common-structure}, so $\sigma(A)=\{1-c\}$ and $\sigma(D)=\{c\}$. Finally, $A$ and $D$ are transitive by Lemma~\ref{lem:no-common-structure}, and so are $A-(1-c)I$ and $D-cI$.
\end{proof}

The identity \eqref{eq:PQ2-as-varphi} gives a simple criterion for the existence of hyperinvariant subspaces of $\Xab$.

\begin{prop}\label{prop:qX2-sufficient}
	Assume that $(P,Q)$ is nontrivial, and let $q$ be a nonzero polynomial such that $q((P-Q)^2)$ is quasinilpotent and $q(c)\neq0$, where $c:=(\alpha+\beta)^2/(4\alpha\beta)$. Then $\Xab$ has a nontrivial closed hyperinvariant subspace.
\end{prop}

\begin{proof}
	By the spectral mapping theorem, $\sigma((P-Q)^2)$ is contained in the zero set of $q$, which is finite and does not contain $c$. Since $\sigma((P-Q)^2)=\varphi_{\alpha,\beta}(\sigma(\Xab))$ and $\varphi_{\alpha,\beta}((\alpha+\beta)/2)=c$, the set $\sigma(\Xab)$ is finite and does not contain $(\alpha+\beta)/2$. By Proposition~\ref{prop:noncritical-singleton-structure}, it is not a singleton, so a Riesz projection of $\Xab$ gives a nontrivial closed hyperinvariant subspace of $\Xab$.
\end{proof}

The preceding proposition yields several concrete criteria for the
existence of hyperinvariant subspaces for $\Xab$.

\begin{cor}\label{cor:special-qX2}
Assume that $(P,Q)$ is nontrivial. Then
$X_{\alpha,\beta}$ admits a nontrivial closed hyperinvariant subspace in
each of the following cases:
\begin{enumerate}
\item[\rm(1)]
$P-Q$ is quasinilpotent and $\alpha+\beta\neq0$;
\item[\rm(2)]
$P+Q-I$ is quasinilpotent and $\alpha\neq\beta$;
\item[\rm(3)]
$PQ-QP$ is quasinilpotent and
$\alpha\neq\pm\beta$.
\end{enumerate}
\end{cor}

\begin{proof}
Apply Proposition~\ref{prop:qX2-sufficient} with
$q(z)=z$, $q(z)=1-z$ and $q(z)=z(z-1)$, respectively. The corresponding
quasinilpotent operators are $(P-Q)^2$ and
\[
(P+Q-I)^2=I-(P-Q)^2,
\qquad
(PQ-QP)^2=(P-Q)^4-(P-Q)^2.
\] Since $c=(\alpha+\beta)^2/(4\alpha\beta)$ and $1-c=-(\alpha-\beta)^2/(4\alpha\beta)$, in each case the stated condition on
$\alpha$ and $\beta$ is precisely $q(c)\neq0$.
\end{proof}

\begin{obs}\label{obs:qX2-scope}
	The subspaces given by Proposition~\ref{prop:qX2-sufficient} and Corollary~\ref{cor:special-qX2} are hyperinvariant for $\Xab$, but they need not be invariant under $P$ and $Q$. If $\sigma(\Xab)$ meets two different sets of the form $\{\lambda,\alpha+\beta-\lambda\}$, then $\sigma((P-Q)^2)$ has at least two points, and Lemma~\ref{lem:riesz-central} gives a common hyperinvariant subspace. Otherwise, $\sigma(\Xab)=\{\lambda,\alpha+\beta-\lambda\}$ with $\lambda\neq(\alpha+\beta)/2$, which is configuration~{\rm(2)} of Theorem~\ref{thm:localization}. Indeed, Proposition~\ref{prop:pair-no-common} with $c=0$ gives pairs without common nontrivial closed invariant subspaces such that $P-Q$ and $PQ-QP$ are quasinilpotent, so Corollary~\ref{cor:special-qX2}(1) and (3) do not settle the existence of common invariant subspaces.
\end{obs}

\subsection{Pairs without common invariant subspaces}\label{subsec:no-common}
We now use the transitive quasinilpotent operator of Lemma~\ref{lem:quasinilpotent-transitive} to show that both configurations in Theorem~\ref{thm:localization} occur.

\begin{prop}\label{prop:pair-no-common}
Let $S\in L(\HH)$ be a transitive quasinilpotent operator and let $c\in\CC$. Put $R:=cI+S$ and, on $\HH\oplus\HH$,
\[
P=\begin{pmatrix}I&0\\0&0\end{pmatrix},
\qquad
Q=\begin{pmatrix}I-R&I-R\\R&R\end{pmatrix}.
\]
Then $P$ is an orthogonal projection, $Q$ is a projection, and $P$ and $Q$ have no common nontrivial closed invariant subspace. Moreover, for $\alpha,\beta\in\CC\setminus\{0\}$, the spectrum of $\Xab$ is the set of roots of $z^2-(\alpha+\beta)z+\alpha\beta c$, and if $c=0$, then $P-Q$ and $[P,Q]$ are quasinilpotent.
\end{prop}

\begin{proof}
A direct computation shows that $Q^2=Q$. The compressions of $Q$ are $A=I-R=(1-c)I-S$ and $D=R=cI+S$, which are transitive on the infinite-dimensional spaces $\ran P$ and $(\ran P)^\perp$, so $P$ and $Q$ have no common nontrivial closed invariant subspace by Proposition~\ref{prop:reduction-to-A-or-D}. By \eqref{eq:diag-P-Q}, $(P-Q)^2=R\oplus R$, so \eqref{eq:key-identity} gives
\[
\Xab^2-(\alpha+\beta)\Xab+\alpha\beta c I=-\alpha\beta(S\oplus S),
\]
which is quasinilpotent. Hence $\sigma(\Xab)$ is contained in the set of roots of $p(z):=z^2-(\alpha+\beta)z+\alpha\beta c$. If $p$ has a double root, then $\sigma(\Xab)$ is this root. If $p$ has two distinct roots, they are different from $(\alpha+\beta)/2$, and if $\sigma(\Xab)$ were a singleton, Proposition~\ref{prop:noncritical-singleton-structure} would imply that $(P,Q)$ is trivial, which is not the case. If $c=0$, then
\[
[P,Q]=\begin{pmatrix}0&I-S\\-S&0\end{pmatrix},
\qquad
[P,Q]^2=-\bigl(S(I-S)\oplus S(I-S)\bigr),
\]
and $S(I-S)$ is quasinilpotent, because $S$ and $I-S$ commute and $\sigma(S)=\{0\}$. Hence $[P,Q]$ is quasinilpotent. Finally, $(P-Q)^2=S\oplus S$ is quasinilpotent, and so is $P-Q$.
\end{proof}

\begin{cor}\label{cor:RR-answer}
There are an orthogonal projection $P$ and a projection $Q$ on $\ell^2\oplus\ell^2$ without a common nontrivial closed invariant subspace such that both $P-Q$ and $PQ-QP$ are quasinilpotent.
\end{cor}

\begin{proof}
Apply Proposition~\ref{prop:pair-no-common} with $c=0$ to the operator of Lemma~\ref{lem:quasinilpotent-transitive}.
\end{proof}

Corollary~\ref{cor:RR-answer} answers the question raised in \cite{RadjaviRosenthal2002}, where such a pair on $\ell_1$ was obtained from Read's operator. The existence of a pair of projections on a Hilbert space with quasinilpotent commutator and without common nontrivial closed invariant subspaces also follows from Lemma~\ref{lem:quasinilpotent-transitive} and \cite[Theorem~3.2]{BalaGhoshSarkar}. For $c=0$, interchanging the two copies of $\HH$ transforms the pair of Proposition~\ref{prop:pair-no-common} into $(I-P_0,Q_0)$, where $(P_0,Q_0)$ is the pair \eqref{eq:model-pair} built from $S$. This is the construction of \cite[Example~3]{RadjaviRosenthal2002}, since replacing $P_0$ by $I-P_0$ changes neither the common invariant subspaces nor the commutator, up to sign. Hence Corollary~\ref{cor:RR-answer} follows from the existence of a transitive quasinilpotent operator on $\ell^2$ (Lemma~\ref{lem:quasinilpotent-transitive}).

\begin{cor}\label{cor:configurations-occur}
Let $\alpha,\beta\in\CC\setminus\{0\}$. There are pairs $(P,Q)$, with $P$ an orthogonal projection and $Q$ a projection, without a common nontrivial closed invariant subspace and such that $\sigma(\Xab)=\{(\alpha+\beta)/2\}$. Moreover, for all $\lambda_0\neq\lambda_1$ with $\lambda_0+\lambda_1=\alpha+\beta$, there are such pairs with $\sigma(\Xab)=\{\lambda_0,\lambda_1\}$. In particular, both remaining configurations of Theorem~\ref{thm:finite-spectrum-summary} contain pairs without common nontrivial closed invariant subspaces.
\end{cor}

\begin{proof}
Let $S$ be the operator of Lemma~\ref{lem:quasinilpotent-transitive}, and apply Proposition~\ref{prop:pair-no-common} with $c=(\alpha+\beta)^2/(4\alpha\beta)$, for which $z^2-(\alpha+\beta)z+\alpha\beta c=(z-(\alpha+\beta)/2)^2$, and with $c=\lambda_0\lambda_1/(\alpha\beta)$, for which $z^2-(\alpha+\beta)z+\alpha\beta c=(z-\lambda_0)(z-\lambda_1)$.
\end{proof}

Allan and Zem\'anek showed that pairs in general position with $(P-Q)^2$ a scalar multiple of the identity have no common nontrivial hyperinvariant subspace \cite[Theorem~4 and Example~7]{AllanZemanek}; such pairs always have common invariant subspaces, since then $A$ is a scalar multiple of the identity. The pairs of Corollary~\ref{cor:configurations-occur} satisfy $\sigma((P-Q)^2)=\{c\}$, but $(P-Q)^2$ is not a scalar multiple of the identity, and they have no common nontrivial closed invariant subspace.

Conversely, up to simultaneous quasisimilarity, the pairs of Proposition~\ref{prop:pair-no-common} are the only pairs without common invariant subspaces for which $\sigma(\Xab)$ is finite. Indeed, let $(P,Q)$ be such a pair, let $c$ be as in Theorem~\ref{thm:localization}, and put $S:=(1-c)I-A$, which is transitive and quasinilpotent. Since $A=I-(cI+S)$, the pair of Proposition~\ref{prop:pair-no-common} built from $S$ and $c$ is the pair \eqref{eq:model-pair} associated with $A$. Hence, by Theorem~\ref{thm:canonical-form}, $(P,Q)$ is simultaneously quasisimilar to it, and simultaneously similar if $c\notin\{0,1\}$, since then $0,1\notin\sigma(A)=\{1-c\}$. For $c\in\{0,1\}$, simultaneous similarity may fail by Example~\ref{ex:not-similar}, where $\sigma(A)=\{0\}$ or $\sigma(A)=\{1\}$.

\section{The central quadratic identity and spectral formulations} \label{sec4:central}
The analysis of $\Xab$ in Section~\ref{sec:spectral} rests on two facts:
the identity \((P-Q)^2=\varphi_{\alpha,\beta}(\Xab)\), which expresses the central
operator \((P-Q)^2\) as a quadratic polynomial in \(\Xab\), and the Riesz splitting of central operators (Lemma~\ref{lem:riesz-central}). We now show that this is a
particular case of a statement valid for \emph{every} element of the algebra generated by $P$ and $Q$: each
$F=f(P,Q)$, where $f$ is a polynomial in two idempotent variables, satisfies a
quadratic identity whose coefficients are polynomials in the central operator
\[
\Y:=I-(P-Q)^2=I-(P+Q-PQ-QP),
\]
and this identity ties the spectrum of $F$ to that of $\Y$. Note that $\Y=PQP+(I-P)(I-Q)(I-P)$; that this operator commutes with $P$ and $Q$ goes back to Davis \cite{Davis1955} (see \cite[Lemma~2]{NRR}). The resulting
criterion contains Theorem~\ref{thm:localization} as a particular case, and applies to the pairs with quasinilpotent commutator considered in \cite{RadjaviRosenthal2002,BalaGhoshSarkar}. Throughout this section, $P$ is an orthogonal projection and $Q$ is a projection in $\HH$.

Let $\mathcal E$ be the algebra of polynomials in two noncommuting variables $p$ and $q$ subject to the relations $p^2=p$ and $q^2=q$ \cite{AllanZemanek}. For every pair $(P,Q)$ of projections, the evaluation $f\mapsto F:=f(P,Q)$ is a homomorphism from $\mathcal E$ onto the algebra generated by $P$ and $Q$. 

The element $y:=1-(p-q)^2$ belongs to the center of $\mathcal E$ \cite[Proposition~2]{AllanZemanek}, and
\begin{equation}\label{eq:central-poly-rules}
	qp=p+q-pq-(1-y),\qquad pqp=yp,\qquad qpq=yq.
\end{equation}
Hence every word reduces to a combination of $1,p,q,pq$ with coefficients in $\CC[y]$, that is, every $f\in\mathcal E$ can be written as
\begin{equation}\label{eq:central-poly-rep}
	f=p_0(y)+p_1(y)p+p_2(y)q+p_3(y)pq,\qquad p_j\in\CC[z],
\end{equation}
so that $F=p_0(\Y)+p_1(\Y)P+p_2(\Y)Q+p_3(\Y)PQ$.

To obtain the quadratic identity, we use the classical representation of the algebra generated by two idempotents by $2\times2$ matrices over a commutative algebra; see \cite{RochSilbermann,BottcherSpitkovsky}. Let $M_2(\CC[z])$ be the algebra of $2\times2$ matrices with entries in $\CC[z]$. The matrices

\begin{equation}\label{eq:matrices-pq}
	\mathbf p:=\begin{pmatrix}1&0\\0&0\end{pmatrix},\qquad
\mathbf q:=\begin{pmatrix}z&1\\ z(1-z)&1-z\end{pmatrix}
\end{equation}

are idempotents, so, exactly as for $(P,Q)$, the evaluation $f\mapsto M_f:=f(\mathbf p,\mathbf q)$ is a homomorphism from $\mathcal E$ into $M_2(\CC[z])$. Since $(\mathbf p-\mathbf q)^2=(1-z)I_2$, we have $y(\mathbf p,\mathbf q)=zI_2$, and for $f$ as in \eqref{eq:central-poly-rep},
\begin{equation}\label{eq:matrix-Mf}
	M_f=\begin{pmatrix}
		p_0+p_1+z(p_2+p_3) & p_2+p_3\\
		z(1-z)\,p_2 & p_0+(1-z)p_2
	\end{pmatrix},
\end{equation}
where $p_j$ stands for $p_j(z)$. If $M_f=0$, that is, if all its entries are the zero polynomial, the entries of \eqref{eq:matrix-Mf} give successively $p_2=0$, $p_3=0$, $p_0=0$ and $p_1=0$, so $f=0$. Hence the representation \eqref{eq:central-poly-rep} is unique, and the homomorphism $f\mapsto M_f$ is injective, that is, $M_f=0$ if and only if $f=0$.

\begin{Def}\label{def:central-trace}
	The \emph{central trace} and \emph{central determinant} of \(f\in\mathcal E\) are the polynomials
	\[
	\theta_f:=\operatorname{tr}M_f,
	\qquad
	\delta_f:=\det M_f .
	\]
	Explicitly, if $f$ is represented as in \eqref{eq:central-poly-rep}, then
	\[
	\theta_f=2p_0+p_1+p_2+z\,p_3,
	\qquad
	\delta_f=\bigl(p_0+p_1+z(p_2+p_3)\bigr)\bigl(p_0+(1-z)p_2\bigr)-z(1-z)(p_2+p_3)p_2 .
	\]
	For $F=f(P,Q)$, the corresponding central operators are $\theta_f(\Y)$ and $\delta_f(\Y)$.
\end{Def}

When no confusion can arise, we write $\theta$ and $\delta$ instead of $\theta_f$ and $\delta_f$.

\begin{thm}\label{thm:central-quadratic}
	Let \(F=f(P,Q)\), with $f\in\mathcal E$. Then
	\begin{equation}\label{eq:central-quadratic-eq}
		F^2-\theta_f(\Y)\,F+\delta_f(\Y)=0.
	\end{equation}
\end{thm}

\begin{proof}
	By the Cayley--Hamilton theorem in $M_2(\CC[z])$,
	\[
	M_f^2-\theta_fM_f+\delta_fI_2=0.
	\]
	Since $f\mapsto M_f$ is a homomorphism with $y\mapsto zI_2$, the element $g:=f^2-\theta_f(y)f+\delta_f(y)$ of $\mathcal E$ satisfies $M_g=0$, so $g=0$ because $f\mapsto M_f$ is injective. Evaluating $g$ at $(P,Q)$ gives \eqref{eq:central-quadratic-eq}.
\end{proof}

\begin{obs}\label{obs:Xab-is-special}
	For \(F=\Xab\), we have $p_1=\alpha$, $p_2=\beta$ and $p_0=p_3=0$, so
	\(\theta(z)=\alpha+\beta\) and
	\(\delta(z)=\alpha\beta(1-z)\). Consequently,
	\eqref{eq:central-quadratic-eq} reads
	\[
	\Xab^2-(\alpha+\beta)\Xab+\alpha\beta(I-\Y)=0,
	\]
	which is \eqref{eq:key-identity}.
\end{obs}

Since $f\mapsto M_f$ is a homomorphism, the central trace is additive and satisfies $\theta_{fh}=\theta_{hf}$, so $\theta_{[f,h]}=0$ for all $f,h\in\mathcal E$. Hence, by Theorem~\ref{thm:central-quadratic}, $[f(P,Q),h(P,Q)]^2=-\delta_{[f,h]}(\Y)$ is central.

For $f\in\mathcal E$ and \(z,w\in\CC\), define
\begin{equation}\label{h-Lambda}
	h_z^f(w):=z^2-z\theta_f(w)+\delta_f(w),
	\qquad
	\Lambda_w^f:=\{z\in\CC:\ h_z^f(w)=0\}.
\end{equation}
We call $\Lambda_w^f$ the \emph{spectral fiber} of $f$ over $w$: it is the set of spectral values of \(F=f(P,Q)\) compatible with the
value \(w\) of the central variable, and it has at most two points. When $f$ is fixed, we simply write $h_z$ and $\Lambda_w$. The next theorem relates the spectra of \(F\) and
\(\Y\) through the central quadratic identity.

\begin{thm}\label{thm:center-detected-by-finite-spectrum}
	Let \(F=f(P,Q)\), with $f\in\mathcal E$. Then
	\begin{enumerate}
		\item[\rm(1)]
		\[
		\sigma(\Y)\subseteq\bigcup_{\lambda\in\sigma(F)}\{\,w\in\CC:\ h_\lambda(w)=0\,\};
		\]
		\item[\rm(2)]
		\[
		\sigma(F)\subseteq\bigcup_{w\in\sigma(\Y)}\Lambda_w.
		\]
	\end{enumerate}
	In particular, if \(\sigma(\Y)=\{a\}\), then every
	\(\lambda\in\sigma(F)\) satisfies
	\[
	\lambda^2-\theta_f(a)\lambda+\delta_f(a)=0.
	\]
	Moreover, if \(\sigma(F)\) is finite and
	\(h_\lambda\not\equiv0\) for every \(\lambda\in\sigma(F)\), then
	\(\sigma(\Y)\) is finite.
\end{thm}

\begin{proof}
Since \(\Y\) is central, it commutes with \(F\). By Zorn's lemma, there is a maximal commutative subalgebra \(\mathcal B\) of $L(\HH)$ containing \(F\) and \(\Y\). It is a closed unital subalgebra, and it is inverse-closed: if \(b\in\mathcal B\) is invertible in \(L(\HH)\), then \(b^{-1}\) commutes with every element of \(\mathcal B\), so \(b^{-1}\in\mathcal B\) by maximality. Hence \(\sigma_{\mathcal B}(F)=\sigma(F)\) and $\sigma_{\mathcal B}(\Y)=\sigma(\Y)$, and by \cite[Theorem~11.5]{RudinFA} every point of $\sigma(F)$, respectively of $\sigma(\Y)$, is of the form $\chi(F)$, respectively $\chi(\Y)$, for some character $\chi$ of $\mathcal B$. Applying a character $\chi$ to \eqref{eq:central-quadratic-eq} gives $h_{\chi(F)}(\chi(\Y))=0$.

(1) If $w\in\sigma(\Y)$, choose $\chi$ with $\chi(\Y)=w$; then $\lambda:=\chi(F)\in\sigma(F)$ and $h_\lambda(w)=0$. The last assertion follows, since under the stated hypothesis the union in (1) is finite.

(2) If $\lambda\in\sigma(F)$, choose $\chi$ with $\chi(F)=\lambda$; then $w:=\chi(\Y)\in\sigma(\Y)$ and $\lambda\in\Lambda_w$.

\end{proof}

The proof only uses that $F$ and $\Y$ commute and satisfy \eqref{eq:central-quadratic-eq}; it applies verbatim to the quadratic operators of Section~\ref{sec 5}.

For pairs without common invariant subspaces, the inclusion in Theorem~\ref{thm:center-detected-by-finite-spectrum}(2) is an equality.

\begin{thm}\label{thm:exact-spectrum}
Let $P$ be an orthogonal projection and $Q$ a projection in $\HH$ without a common nontrivial closed invariant subspace. Then $\sigma(\Y)$ is connected and
\[
\sigma(f(P,Q))=\bigcup_{a\in\sigma(\Y)}\Lambda_a^f
\qquad\text{for every } f\in\mathcal E.
\]
\end{thm}

\begin{proof}
	If $\sigma(\Y)$ were disconnected, Lemma~\ref{lem:riesz-central} would give a common hyperinvariant subspace. Fix $f\in\mathcal E$ and put $F:=f(P,Q)$. The inclusion $\subseteq$ is Theorem~\ref{thm:center-detected-by-finite-spectrum}(2). Recall that $\mathbf p$ and $\mathbf q=\mathbf q(z)$ are the matrices in \eqref{eq:matrices-pq}, so that $f(\mathbf p,\mathbf q(a))=M_f(a)$, whose set of eigenvalues is $\Lambda_a^f$. Let $a\in\sigma(\Y)$ and $\lambda\in\Lambda_a^f$; we show that $\lambda\in\sigma(F)$.
	
	\emph{Case 1: $a\notin\{0,1\}$.} Put $x:=1-a$, which belongs to $\sigma((P-Q)^2)\setminus\{0,1\}$, and let $s\in\CC$ with $s^2=x(1-x)=a(1-a)$. By \cite[Theorem~6.1(a),(c)]{BottcherSpitkovsky}, applied in the Banach algebra $L(\HH)$, there is an algebra homomorphism $\Phi_x$ from the closed algebra generated by $I$, $P$ and $Q$ into $\CC^{2\times2}$ such that
	\[
	\Phi_x(P)=\mathbf p,\qquad \Phi_x(Q)=\begin{pmatrix}a&s\\ s&1-a\end{pmatrix},
	\]
	and an element whose image under $\Phi_x$ is not invertible is not invertible in $L(\HH)$. Since $s\neq0$, the matrix $\begin{psmallmatrix}1&0\\0&s^{-1}\end{psmallmatrix}$ commutes with $\mathbf p$ and conjugates $\mathbf q(a)$ into $\Phi_x(Q)$, so $\Phi_x(F-\lambda I)$ is similar to $M_f(a)-\lambda I$, which is not invertible. Hence $\lambda\in\sigma(F)$.
	
	\emph{Case 2: $a\in\{0,1\}$ and $\sigma(\Y)\neq\{a\}$.} Since $\sigma(\Y)$ is connected and has more than one point, there are $a_k\in\sigma(\Y)\setminus\{0,1\}$ with $a_k\to a$. By Case~1, $\Lambda_{a_k}^f\subseteq\sigma(F)$. The roots of the monic polynomials $z^2-\theta_f(a_k)z+\delta_f(a_k)$ converge to those of $z^2-\theta_f(a)z+\delta_f(a)$, so $\lambda$ is a limit of points of $\sigma(F)$, and $\lambda\in\sigma(F)$.
	
	\emph{Case 3: $\sigma(\Y)=\{a\}$ with $a\in\{0,1\}$.} Since
	\[
	\mathbf q(0)=\begin{pmatrix}0&1\\0&1\end{pmatrix}
	\qquad\text{and}\qquad
	\mathbf q(1)=\begin{pmatrix}1&1\\0&0\end{pmatrix}
	\]
	and $\mathbf p$ are upper triangular, $M_f(a)$ is upper triangular, so \[\Lambda_0^f=\{f(1,0),f(0,1)\},\qquad \Lambda_1^f=\{f(1,1),f(0,0)\}.\] By \eqref{eq:key-identity} with $\alpha=1$ and $\beta=2$, $\sigma(P+2Q)$ is contained in the set of roots of $z^2-3z+2(1-a)$, that is, in $\{1,2\}$ if $a=0$ and in $\{0,3\}$ if $a=1$. Since $(P,Q)$ is nontrivial and $3/2$ is not in these sets, Proposition~\ref{prop:noncritical-singleton-structure} shows that $\sigma(P+2Q)$ is not a singleton, so $\sigma(P+2Q)=\{1,2\}$ if $a=0$ and $\sigma(P+2Q)=\{0,3\}$ if $a=1$. By \cite[Theorem~6.1(b)]{BottcherSpitkovsky}, for each $\mu\in\sigma(P+2Q)$ there is a character $\Gamma_\mu$ of the closed algebra generated by $I$, $P$ and $Q$, with
	\[
	\Gamma_1(F)=f(1,0),\qquad \Gamma_2(F)=f(0,1),\qquad \Gamma_0(F)=f(0,0),\qquad \Gamma_3(F)=f(1,1).
	\]
	Hence $\Gamma_\mu(F-\lambda I)=0$ for some $\mu\in\sigma(P+2Q)$, and $F-\lambda I$ is not invertible by \cite[Theorem~6.1(c)]{BottcherSpitkovsky}. Thus $\lambda\in\sigma(F)$.
\end{proof}

For instance, if $P$ and $Q$ have no common nontrivial closed invariant subspace, then $\sigma(\Xab)$ is the set of roots of the polynomials $z^2-(\alpha+\beta)z+\alpha\beta(1-a)$, $a\in\sigma(\Y)$, and $\sigma(PQ-QP)=\{z\in\CC:\ z^2=a(a-1),\ a\in\sigma(\Y)\}$, by Remark~\ref{obs:Xab-is-special} and Example~\ref{obs:fiber-Xab-commutator2}. Theorem~\ref{thm:exact-spectrum} is thus a consequence of the symbol calculus of Roch and Silbermann \cite{RochSilbermann} and Gohberg and Krupnik (see \cite[Theorem~6.1]{BottcherSpitkovsky}), together with Lemma~\ref{lem:riesz-central} and Proposition~\ref{prop:noncritical-singleton-structure}.

\begin{cor}\label{cor:finite-central-spectrum}
Let $P$ be an orthogonal projection and $Q$ a projection in $\HH$ without a common nontrivial closed invariant subspace. The following conditions are equivalent:
\begin{enumerate}
\item[\rm i)] $\sigma(f(P,Q))$ is finite for some $f\in\mathcal E$ such that $\theta_f$ or $\delta_f$ is not constant;
\item[\rm ii)] $\sigma(\Y)$ is finite;
\item[\rm iii)] $\sigma(\Y)$ is a singleton;
\item[\rm iv)] $\sigma(f(P,Q))$ has at most two points for every $f\in\mathcal E$.
\end{enumerate}
\end{cor}

\begin{proof}
To prove that i) implies ii), let $f$ be as in i). By Theorem~\ref{thm:exact-spectrum}, for every $a\in\sigma(\Y)$ the roots of $z^2-\theta_f(a)z+\delta_f(a)$ belong to the finite set $\sigma(f(P,Q))$. Since $\theta_f(a)$ and $\delta_f(a)$ are the sum and the product of these roots, the sets $\theta_f(\sigma(\Y))$ and $\delta_f(\sigma(\Y))$ are finite. They are also connected, because $\sigma(\Y)$ is connected, so they are singletons. As $\theta_f$ or $\delta_f$ is a nonconstant polynomial, $\sigma(\Y)$ is finite. Since $\sigma(\Y)$ is connected, ii) implies iii). If iii) holds, iv) follows from Theorem~\ref{thm:exact-spectrum}, since $\Lambda_a^f$ has at most two points. Finally, iv) implies i) with $f=\alpha p+\beta q$, for which $\delta_f(z)=\alpha\beta(1-z)$.
\end{proof}

In particular, condition i) holds if $\sigma(\Xab)$ is finite for some $\alpha,\beta\in\CC\setminus\{0\}$. The condition on $\theta_f$ and $\delta_f$ cannot be removed: if both are constant, then $f(P,Q)$ satisfies a quadratic equation with scalar coefficients, so its spectrum is always finite, as for $f=p$. On the other hand, Corollary~\ref{cor:finite-central-spectrum} applies even if $h_z^f\equiv0$ for some $z\in\Lambda_a^f$. For instance, for $f=yp$, so that $F=\Y P$, we have $\theta_f(z)=z$ and $\delta_f=0$, hence $\Lambda_a^f=\{0,a\}$ and $h_0^f\equiv0$.

If \(h_z\equiv0\) for some \(z\in\CC\), then
\(\delta(w)=z\theta(w)-z^2\) identically, and the spectral value \(z\)
places no restriction on the spectrum of \(\Y\).
Excluding this degenerate case, Theorem~\ref{thm:center-detected-by-finite-spectrum} and Lemma~\ref{lem:riesz-central}
yield the following finite-spectrum criterion.

\begin{cor}\label{cor:finite-spectrum-fiber-good}
Let \(F=f(P,Q)\), with $f\in\mathcal E$, and assume that \(\sigma(F)\) is finite, \(h_\lambda\not\equiv0\) for every \(\lambda\in\sigma(F)\), and
	\(\sigma(F)\not\subseteq\Lambda_w\) for every \(w\in\CC\). Then
	\((P,Q)\) has a nontrivial closed hyperinvariant subspace.
\end{cor}

\begin{proof}
	By Theorem~\ref{thm:center-detected-by-finite-spectrum}(1),
	\(\sigma(\Y)\) is finite. If \(\sigma(\Y)\) contains more than one point,
	Lemma~\ref{lem:riesz-central} applied to \(\Y\) yields a nontrivial closed
	hyperinvariant subspace for the pair $(P,Q)$. Otherwise,
	\(\sigma(\Y)=\{w_0\}\), and
	Theorem~\ref{thm:center-detected-by-finite-spectrum}(2) implies that
	\(\sigma(F)\subseteq\Lambda_{w_0}\), contrary to the hypothesis.
\end{proof}

\begin{cor}\label{cor:finite-spectrum-fiber-cases}
Let \(F=f(P,Q)\), with $f\in\mathcal E$, and assume that \(\sigma(F)\) is finite and \(h_\lambda\not\equiv0\) for every \(\lambda\in\sigma(F)\). Then the pair $(P,Q)$ has a nontrivial closed hyperinvariant
	subspace if one of the following holds:
	\begin{enumerate}
		\item[\rm(1)] \(\sigma(F)\) has at least three points;
		\item[\rm(2)] \(\sigma(F)=\{\lambda_0,\lambda_1\}\), with
		\(\lambda_0\neq\lambda_1\), and there is no \(w\in\CC\) such that
		\(\theta(w)=\lambda_0+\lambda_1\) and
		\(\delta(w)=\lambda_0\lambda_1\).
	\end{enumerate}
\end{cor}

\begin{proof}
	For each \(w\in\CC\), the set \(\Lambda_w\) has at most two points, so
	(1) implies \(\sigma(F)\not\subseteq\Lambda_w\) for every \(w\in\CC\). In
	case (2), the inclusion \(\sigma(F)\subseteq\Lambda_w\) holds if and only if
	\(\Lambda_w=\{\lambda_0,\lambda_1\}\), that is,
	\(\theta(w)=\lambda_0+\lambda_1\) and
	\(\delta(w)=\lambda_0\lambda_1\). In both cases
	Corollary~\ref{cor:finite-spectrum-fiber-good} applies.
\end{proof}

If \(\sigma(F)=\{\lambda\}\) and \(h_\lambda\not\equiv0\), then $h_\lambda$ has a root $w$ by Theorem~\ref{thm:center-detected-by-finite-spectrum}(1), and $\sigma(F)\subseteq\Lambda_w$; hence singletons are never covered by Corollary~\ref{cor:finite-spectrum-fiber-good}. In particular, Theorem~\ref{thm:finite-spectrum-summary} is the case $f=\alpha p+\beta q$ of Corollary~\ref{cor:finite-spectrum-fiber-cases} (see Example~\ref{obs:fiber-Xab-commutator1} below).

Corollary~\ref{cor:finite-spectrum-fiber-cases} reduces the finite-spectrum
analysis to the case where
\(\sigma(F)\subseteq\Lambda_a^f\) for some \(a\). The next theorem describes the pairs without common invariant subspaces in this residual case, and provides examples of them.

\begin{thm}\label{thm:qisp-fiber}
Let $f\in\mathcal E$ and $a\in\CC$.
\begin{enumerate}
\item[\rm(1)] Assume that $\theta_f$ or $\delta_f$ is not constant, and let $P$ be an orthogonal projection and $Q$ a projection in $\HH$ such that
\begin{equation}\label{eq:fiber-condition}
\sigma(f(P,Q))\subseteq\Lambda_a^f.
\end{equation}
If $P$ and $Q$ have no common nontrivial closed invariant subspace, then $\sigma(\Y)=\{w_0\}$ for some $w_0\in\CC$, $\sigma(f(P,Q))=\Lambda_{w_0}^f\subseteq\Lambda_a^f$, and $A-w_0I$ and $D-(1-w_0)I$ are transitive and quasinilpotent.
\item[\rm(2)] Let $S\in L(\HH)$ be transitive and quasinilpotent, and put, on $\HH\oplus\HH$,
\[
P:=\begin{pmatrix}I&0\\0&0\end{pmatrix},
\qquad
Q:=\begin{pmatrix}aI-S&aI-S\\(1-a)I+S&(1-a)I+S\end{pmatrix}.
\]
Then $P$ is an orthogonal projection, $Q$ is a projection, $P$ and $Q$ have no common nontrivial closed invariant subspace, and $\sigma(f(P,Q))=\Lambda_a^f$.
\end{enumerate}
\end{thm}

\begin{proof}
(1) Since $\Lambda_a^f$ is finite, Corollary~\ref{cor:finite-central-spectrum} gives $\sigma(\Y)=\{w_0\}$ for some $w_0\in\CC$, and $\sigma(f(P,Q))=\Lambda_{w_0}^f$ by Theorem~\ref{thm:exact-spectrum}. By \eqref{eq:diag-P-Q}, $\Y=A\oplus(I-D)$, and both summands act on nonzero spaces by Lemma~\ref{lem:no-common-structure}, so $\sigma(A)=\{w_0\}$ and $\sigma(D)=\{1-w_0\}$. Since $A$ and $D$ are transitive by Lemma~\ref{lem:no-common-structure}, the conclusion follows.

(2) Note that $(P,Q)$ is the pair of Proposition~\ref{prop:pair-no-common} with $c=1-a.$ By Proposition~\ref{prop:pair-no-common}, $P$ and $Q$ have no common nontrivial closed invariant subspace, and $\Y=(aI-S)\oplus(aI-S)$ by \eqref{eq:diag-P-Q}, so $\sigma(\Y)=\{a\}$. Theorem~\ref{thm:exact-spectrum} gives $\sigma(f(P,Q))=\Lambda_a^f$.
\end{proof}

We apply Theorem~\ref{thm:qisp-fiber} to the two main examples considered
in this paper.

\begin{ex}\label{obs:fiber-Xab-commutator1}
	Let $f=\alpha p+\beta q$, so that \(F=\Xab\), with \(\alpha, \beta\in\CC\setminus \{0\}\). By Remark~\ref{obs:Xab-is-special},
	\[
	h_z^{f}(w)=z^2-(\alpha+\beta)z+\alpha\beta(1-w),
	\]
	 and $\delta_f(w)=\alpha\beta(1-w)$ is not constant. The
	fiber \(\Lambda_a^{f}\) is the set of roots of
	\(z^2-(\alpha+\beta)z+\alpha\beta(1-a)=0\). If it has two distinct points,
	say \(\Lambda_a^{f}=\{\lambda_0,\lambda_1\}\), then
	\(\lambda_0+\lambda_1=\alpha+\beta\). For a nontrivial pair \((P,Q)\), the
	condition \(\sigma(\Xab)\subseteq\{\lambda_0,\lambda_1\}\) is then
	equivalent to \(\sigma(\Xab)=\{\lambda_0,\lambda_1\}\): if the spectrum
	were a singleton, then it would be different from $\{(\alpha+\beta)/2\}$, and
	Proposition~\ref{prop:noncritical-singleton-structure} would force
	\((P,Q)\) to be trivial. If the fiber has a double root, then
	\(a=-(\alpha-\beta)^2/(4\alpha\beta)\) and the condition becomes
	\(\sigma(\Xab)=\{(\alpha+\beta)/2\}\). Thus, for this choice of $f$, Theorem~\ref{thm:qisp-fiber} recovers Theorem~\ref{thm:localization} and Proposition~\ref{prop:pair-no-common}.
\end{ex}

\begin{ex}\label{obs:fiber-Xab-commutator2}
	Let $f=pq-qp$, so that \(F=PQ-QP\). Since $qp=p+q-pq-(1-y)$, we have $f=(1-y)-p-q+2pq$, and Definition~\ref{def:central-trace} gives \(\theta_{f}=0\) and
	\(\delta_{f}(w)=w(1-w)\); in particular, $(PQ-QP)^2=-\Y(I-\Y)$. Hence
	\(\Lambda_a^{f}=\{z\in\CC:\ z^2+a(1-a)=0\}\)
	 and $\delta_f$ is not constant, so Theorem~\ref{thm:qisp-fiber}(1) applies.

	If \(a\in\{0,1\}\), then
	\(\Lambda_a^{f}=\{0\}\), and Theorem~\ref{thm:qisp-fiber} describes the pairs with quasinilpotent commutator and without common nontrivial closed invariant subspaces: up to scalar translations, their compressions are transitive quasinilpotent operators. This is consistent with \cite[Theorem~3.2]{BalaGhoshSarkar}, where it is shown that every such pair has a common nontrivial closed invariant subspace if and only if every quasinilpotent operator has a nontrivial closed invariant subspace; Proposition~\ref{prop:pair-no-common} with $c=0$ gives such pairs without common invariant subspaces.

	If \(a\notin\{0,1\}\), then
	\(\Lambda_a^{f}=\{\lambda,-\lambda\}\), where
	\(\lambda^2=-a(1-a)\neq0\). Moreover,
	\[
	PQ-QP=
	\begin{pmatrix}
		0&B\\
		-C&0
	\end{pmatrix}
	\]
	with respect to \(\HH=\ran P\oplus(\ran P)^\perp\), so, if
	\(J:=I\oplus(-I)\), then \(J(PQ-QP)J=-(PQ-QP)\), and
	\(\sigma(PQ-QP)=-\sigma(PQ-QP)\). Thus, whenever
	\(\sigma(PQ-QP)\subseteq\{\lambda,-\lambda\}\), the spectrum cannot be a
	singleton, and necessarily
	\(\sigma(PQ-QP)=\{\lambda,-\lambda\}\).
\end{ex}

\section{Quadratic operators}\label{sec 5}

The quadratic identity of Section~\ref{sec4:central} for pairs of
projections extends to algebras generated by two quadratic operators. Let \(A,B\in L(\HH)\) satisfy
\[
A^2=a_1A+a_0 I,\qquad B^2=b_1B+b_0 I,
\]
with $a_0,a_1,b_0,b_1\in\CC$ (in this section, $A$ and $B$ no longer denote the blocks of \eqref{eq:block-PQ}). Put
$X:=A-\frac{a_1}{2}I$ and $W:=B-\frac{b_1}{2}I$.
Then \(X^2=\kappa_A I\) and \(W^2=\kappa_B I\), where
\(\kappa_A:=a_0+a_1^2/4\) and \(\kappa_B:=b_0+b_1^2/4\).
The analogue of the central variable \(\Y\) is the anticommutator
\[
\Z:=XW+WX=AB+BA-b_1 A-a_1 B+\frac{a_1b_1}{2}I.
\]
Indeed, \(\Z\) commutes with \(X\) and \(W\), since
\(X(XW+WX)=\kappa_A W+XWX=(XW+WX)X\), and similarly for \(W\).
Hence \(\Z\) is central in \(\operatorname{alg}(A,B)\), the unital algebra generated by \(A\) and \(B\).

As in Section~\ref{sec4:central}, we work first in an abstract algebra. Let $\mathcal Q$ be the algebra of polynomials in two noncommuting variables $x$ and $w$ subject to the relations $x^2=\kappa_A$ and $w^2=\kappa_B$. Since $X^2=\kappa_AI$ and $W^2=\kappa_BI$, the evaluation $f\mapsto F:=f(X,W)$ is a homomorphism from $\mathcal Q$ onto $\operatorname{alg}(A,B)$. Put $y:=xw+wx$, which is central in $\mathcal Q$ by the computation above. Since
\[
wx=y-xw,\qquad xwx=yx-\kappa_A w,\qquad wxw=yw-\kappa_B x,
\]
every word reduces to a combination of $1,x,w,xw$ with coefficients in $\CC[y]$, so every $f\in\mathcal Q$ can be written as
\begin{equation}\label{eq:quadratic-representation}
	f=u_0(y)+u_1(y)x+u_2(y)w+u_3(y)xw,\qquad u_j\in\CC[z],
\end{equation}
and then $F=u_0(\Z)+u_1(\Z)X+u_2(\Z)W+u_3(\Z)XW$. As in Section~\ref{sec4:central}, the quadratic identity follows from a representation by $2\times2$ matrices over $\CC[z]$. Fix $t\in\CC$ with $t^2=\kappa_B$, and let
\[
X_0:=\begin{pmatrix}0&1\\ \kappa_A&0\end{pmatrix},\qquad
W_0:=\begin{pmatrix}t&0\\ z&-t\end{pmatrix}.
\]
Then $X_0^2=\kappa_AI_2$ and $W_0^2=\kappa_BI_2$, so, exactly as for $(X,W)$, the evaluation $f\mapsto M_f:=f(X_0,W_0)$ is a homomorphism from $\mathcal Q$ into $M_2(\CC[z])$. Since $X_0W_0+W_0X_0=zI_2$, we have $y(X_0,W_0)=zI_2$, and, as $X_0W_0=\begin{psmallmatrix}z&-t\\ \kappa_At&0\end{psmallmatrix}$, for $f$ as in \eqref{eq:quadratic-representation},
\begin{equation}\label{eq:matrix-Mf-quadratic}
	M_f=\begin{pmatrix}
		u_0+t\,u_2+z\,u_3 & u_1-t\,u_3\\
		\kappa_Au_1+z\,u_2+\kappa_At\,u_3 & u_0-t\,u_2
	\end{pmatrix},
\end{equation}
where $u_j$ stands for $u_j(z)$. If $M_f=0$, the diagonal entries give $u_0=t\,u_2$ and $2t\,u_2+z\,u_3=0$, and the off-diagonal entries give $u_1=t\,u_3$ and $z\,u_2+2\kappa_At\,u_3=0$. Eliminating $u_3$ and $u_2$, respectively, from the last two equations, we get
\[
(4\kappa_A\kappa_B-z^2)\,u_2=0
\qquad\text{and}\qquad
(4\kappa_A\kappa_B-z^2)\,u_3=0,
\]
so $u_2=u_3=0$, because $4\kappa_A\kappa_B-z^2$ is a nonzero polynomial, and then $u_0=u_1=0$. Hence the representation \eqref{eq:quadratic-representation} is unique, and $f\mapsto M_f$ is injective.

\begin{Def}\label{def:quadratic-trace-det}
	The \emph{central trace} and \emph{central determinant} of $f\in\mathcal Q$ are the polynomials
	\[
	\theta_f:=\operatorname{tr}M_f,\qquad \delta_f:=\det M_f.
	\]
	Explicitly, if $f$ is represented as in \eqref{eq:quadratic-representation}, then
	\[
	\theta_f=2u_0+z\,u_3,\qquad
	\delta_f=u_0^2+z\,u_0u_3-\kappa_A u_1^2-z\,u_1u_2-\kappa_B u_2^2+\kappa_A\kappa_B u_3^2;
	\]
	in particular, they do not depend on the choice of $t$. For $F=f(X,W)$, the corresponding central operators are $\theta_f(\Z)$ and $\delta_f(\Z)$.
\end{Def}

As before, we write $\theta$ and $\delta$ when $f$ is fixed.

\begin{prop}\label{prop:quadratic-central-CH}
	For every \(f\in\mathcal Q\), the operator $F=f(X,W)$ satisfies
	\[
	F^2-\theta_f(\Z)F+\delta_f(\Z)=0.
	\]
\end{prop}

\begin{proof}
	By the Cayley--Hamilton theorem, $M_f^2-\theta_fM_f+\delta_fI_2=0$. Since $f\mapsto M_f$ is an injective homomorphism with $y\mapsto zI_2$, we get $f^2-\theta_f(y)f+\delta_f(y)=0$ in $\mathcal Q$, and the identity follows by evaluation at $(X,W)$.
\end{proof}

The algebraic and spectral consequences of the central quadratic identity in Section~\ref{sec4:central} extend to this setting, with \(\Z\) replacing \(\Y\); for instance, as in Section~\ref{sec4:central}, the square of every commutator in \(\operatorname{alg}(A,B)\) is central.

The spectral fibers of Section~\ref{sec4:central} are defined in the same way: for $f\in\mathcal Q$ and \(z,w\in\CC\),
\begin{equation}\label{h-Lambda2}
	h_z^f(w):=z^2-z\theta_f(w)+\delta_f(w),
	\qquad
	\Lambda_w^f:=\{z\in\CC:\ h_z^f(w)=0\},
\end{equation}
and we write $h_z$ and $\Lambda_w$ when $f$ is fixed.

\begin{prop}\label{prop:quadratic-spectral-fibers}
	Let $f\in\mathcal Q$ and \(F=f(X,W)\). Then
	\[
	\sigma(\Z)\subseteq\bigcup_{z\in\sigma(F)}\{w\in\CC:\ h_z(w)=0\},
	\qquad
	\sigma(F)\subseteq\bigcup_{w\in\sigma(\Z)}\Lambda_w.
	\]
	In particular, if \(\sigma(F)\) is finite and \(h_z\not\equiv0\) for
	every \(z\in\sigma(F)\), then \(\sigma(\Z)\) is finite.
\end{prop}

\begin{proof}
	The proof is the same as that of
	Theorem~\ref{thm:center-detected-by-finite-spectrum}, with \(\Z\) in place of
	\(\Y\).
\end{proof}

\begin{cor}\label{cor:quadratic-finite-spectrum}
	Let $f\in\mathcal Q$ and \(F=f(X,W)\). Assume that \(\sigma(F)\) is finite and that \(h_\lambda\not\equiv0\) for every
	\(\lambda \in\sigma(F)\). If \(\sigma(F)\not\subseteq\Lambda_w\) for every
	\(w\in\CC\), then the pair \((A,B)\) has a nontrivial closed hyperinvariant subspace.
\end{cor}

\begin{proof}
	By Proposition~\ref{prop:quadratic-spectral-fibers}, \(\sigma(\Z)\) is
	finite. If it has more than one point, the proof of Lemma~\ref{lem:riesz-central} applies verbatim to the pair $(A,B)$, since it only uses that $\Z$ is a central element of $\operatorname{alg}(A,B)$; hence $A$ and $B$ have a nontrivial closed hyperinvariant subspace. If \(\sigma(\Z)=\{w_0\}\), then
	Proposition~\ref{prop:quadratic-spectral-fibers} gives
	\(\sigma(F)\subseteq\Lambda_{w_0}\), contrary to the hypothesis.
\end{proof}

As mentioned in the introduction, \cite[Theorem~1]{Nordgren1988}, which extends the equivalence of \cite{NRR}, encodes every bounded operator $T$ by a pair of quadratic operators on $\HH\oplus\HH$ in such a way that $T$ has a nontrivial closed invariant subspace if and only if the pair has a common nontrivial closed invariant subspace.

Since replacing \(A\) by \(cA+dI\), with \(c\neq0\), does not change its
invariant subspaces, after translating by scalars, rescaling the nonzero
roots to \(\pm1\) and, if necessary, interchanging \(A\) and \(B\), we are reduced to the three normal forms
\[
\text{\rm(I)}\ A^2=B^2=0,\qquad
\text{\rm(II)}\ A^2=0,\ B^2=I,\qquad
\text{\rm(III)}\ A^2=B^2=I.
\]
In each of them the quadratic relations have no linear term, so \(X=A\),
\(W=B\), and the central variable is the anticommutator
$\Z=AB+BA$. The last model reduces to pairs of projections: if $A^2=B^2=I$, then $P:=(I+A)/2$ and $Q:=(I+B)/2$ are projections with the same common invariant subspaces as $A$ and $B$, after a simultaneous similarity we may assume that $P$ is orthogonal, and $AB+BA=4\Y-2I$, where $\Y=I-(P-Q)^2$. Hence we only consider models (I) and (II), in which $A^2=0$.

\begin{lema}[{see the proof of \cite[Theorem~1]{Nordgren1988}}]\label{lem:nordgren-inflation}
	Let \(A,B\in L(\HH)\) satisfy \(A^2=0\) and
	\(B^2=\mu^2I\) for some $\mu\in\CC$, and put \(\Z:=AB+BA\) and
	\(\mathcal V:=\clran A\). Then \(\mathcal V\) is
	\(\Z\)-invariant. If either \(\dim\mathcal V\le1\), or \(\Z|_{\mathcal V}\) has a nontrivial closed invariant
	subspace, then \(A\) and \(B\) have a common nontrivial closed invariant
	subspace.
\end{lema}

The pairs in the next theorem are those of cases (i) and (ii) in the proof of \cite[Theorem~1]{Nordgren1988}, built from a transitive quasinilpotent operator; for them, $\Z$ is a scalar translate of $S_0\oplus S_0$. The new ingredient of this section is the central calculus above, which leads to the spectral fiber formulation of Theorem~\ref{thm:qisp-quadratic-fibers}.

\begin{thm}\label{thm:qisp-quadratic-models}
	Fix one of the models {\rm(I)} or {\rm(II)}, and put $\Z:=AB+BA$.
	\begin{enumerate}
		\item[\rm(1)] Let $A,B$ be a pair in the chosen model with $\sigma(\Z)=\{w_0\}$. If $A$ and $B$ have no common nontrivial closed invariant subspace, then $\mathcal V=\clran A$ is infinite-dimensional and $(\Z-w_0I)|_{\mathcal V}$ is transitive and quasinilpotent.
		\item[\rm(2)] Let $a\in\CC$ and let $S_0\in L(\HH)$ be transitive and quasinilpotent. In model {\rm(I)}, let
		\[
		A:=\begin{pmatrix}0&I\\0&0\end{pmatrix},
		\qquad
		B:=\begin{pmatrix}0&0\\aI+S_0&0\end{pmatrix};
		\]
		in model {\rm(II)}, set \(S:=(1-\frac{a}{2})I-\frac12S_0\), and let
		\[
		A:=\begin{pmatrix}0&I\\0&0\end{pmatrix},
		\qquad
		B:=\begin{pmatrix}2S-I&2S\\2I-2S&I-2S\end{pmatrix}.
		\]
		Then $A$ and $B$ belong to the chosen model, $\Z=(aI+S_0)\oplus(aI+S_0)$, and $A$ and $B$ have no common nontrivial closed invariant subspace.
	\end{enumerate}
\end{thm}

\begin{proof}
	(1) Since $A$ and $B$ have no common nontrivial closed invariant subspace, Lemma~\ref{lem:nordgren-inflation} shows that $\dim\mathcal V\ge2$ and that $\Z|_{\mathcal V}$ is transitive; hence $\mathcal V$ is infinite-dimensional, since otherwise $\Z|_{\mathcal V}$ would have an eigenvector. Moreover, $(\Z-w_0I)|_{\mathcal V}$ is quasinilpotent, because $\|((\Z-w_0I)|_{\mathcal V})^n\|\le\|(\Z-w_0I)^n\|$ for every $n\ge1$.
	
	(2) A direct computation shows that $A$ and $B$ belong to the chosen model and that $\Z=(aI+S_0)\oplus(aI+S_0)$. These are the pairs of cases (i) and (ii) in the proof of \cite[Theorem~1]{Nordgren1988}, with $T=aI+S_0$ in model {\rm(I)} and $T=S$ in model {\rm(II)}, and it is shown there that a common nontrivial closed invariant subspace of $A$ and $B$ yields a nontrivial closed invariant subspace of $T$. Since $T$ is transitive, the conclusion follows.
\end{proof}

Since there is a transitive quasinilpotent operator (Lemma~\ref{lem:quasinilpotent-transitive}), Theorem~\ref{thm:qisp-quadratic-models}(2) with $a=0$ in model {\rm(I)} gives, for instance, operators $A,B$ with $A^2=B^2=0$ and $\sigma(AB+BA)=\{0\}$ without common nontrivial closed invariant subspaces.

More generally, replacing \(\Z\) by an arbitrary element
\(F=f(A,B)\) and using
Proposition~\ref{prop:quadratic-central-CH} in place of
Theorem~\ref{thm:central-quadratic}, Theorem~\ref{thm:qisp-fiber}
extends to models {\rm(I)} and {\rm(II)}. Fix one of them, so that $(\kappa_A,\kappa_B)$ is $(0,0)$ or $(0,1)$, respectively, and let $\mathcal Q$ be the corresponding algebra.

\begin{thm}\label{thm:qisp-quadratic-fibers}
	Fix one of the models {\rm(I)} or {\rm(II)}, let $f\in\mathcal Q$ and $a\in\CC$ be such that $h_z^f\not\equiv0$ for every $z\in\Lambda_a^f$, and let $A,B$ be a pair in the chosen model such that
	\begin{equation}\label{eq:fiber-condition-quadratic}
		\sigma(f(A,B))\subseteq\Lambda_a^f.
	\end{equation}
	If $A$ and $B$ have no common nontrivial closed invariant subspace, then $\sigma(\Z)=\{w_0\}$ for some $w_0\in\CC$, the space $\mathcal V=\clran A$ is infinite-dimensional, and $(\Z-w_0I)|_{\mathcal V}$ is transitive and quasinilpotent.
\end{thm}

\begin{proof}
	Since $\sigma(f(A,B))\subseteq\Lambda_a^f$ is finite, Proposition~\ref{prop:quadratic-spectral-fibers} shows that $\sigma(\Z)$ is finite. If $\sigma(\Z)$ contained more than one point, the proof of Corollary~\ref{cor:quadratic-finite-spectrum} would yield a common nontrivial closed invariant subspace. Hence $\sigma(\Z)=\{w_0\}$, and Theorem~\ref{thm:qisp-quadratic-models}(1) applies.
\end{proof}

Conversely, the pairs of Theorem~\ref{thm:qisp-quadratic-models}(2) satisfy $\sigma(\Z)=\{a\}$, so they satisfy \eqref{eq:fiber-condition-quadratic} for every $f\in\mathcal Q$ by Proposition~\ref{prop:quadratic-spectral-fibers}, and they have no common nontrivial closed invariant subspace.

\begin{ex}\label{ex:square-zero-fibers}
	Consider model {\rm(I)}, where \(A^2=B^2=0\) and
	\(\Z=AB+BA\).
	Taking \(f=xw+wx\), so that $F=\Z$, the central identity reads
	\(F^2-2\Z F+\Z^2=0\), and
	\(\Lambda_a^f=\{a\}\). Hence the condition
	\(\sigma(\Z)\subseteq\Lambda_a^f\) is
	\(\sigma(\Z)\subseteq\{a\}\); in particular, \(a=0\) corresponds to the case of a
	quasinilpotent anticommutator.
	
	Now let \(f=\alpha x+\beta w\), so that $F=\alpha A+\beta B$, with \(\alpha\beta\neq0\). Since
	\(F^2=\alpha\beta\Z\), we have
	\[
	h_z^{f}(w)=z^2-\alpha\beta w,
	\qquad
	\Lambda_a^{f}=\{z\in\CC:\ z^2=\alpha\beta a\}.
	\]
	Thus \(a=0\) corresponds to the quasinilpotent case for
	\(\alpha A+\beta B\), whereas \(a\neq0\) yields the
	two-point spectral restriction
	$\sigma(\alpha A+\beta B)\subseteq\{\lambda,-\lambda\}$, with
	$\lambda^2=\alpha\beta a$.
	
	Finally, let \(f=xw-wx\), so that $F=AB-BA$. Since \(F^2=\Z^2\), we have
	\[
	h_z^{f}(w)=z^2-w^2,
	\qquad
	\Lambda_a^{f}=\{a,-a\}.
	\]
	Hence \(a=0\) corresponds to the case of a quasinilpotent commutator, while
	\(a\neq0\) yields the two-point spectral restriction
	$\sigma(AB-BA)\subseteq\{a,-a\}$.
\end{ex}

\section*{Acknowledgments}
We thank Dijana Ili\v{s}evi\'c for helpful discussions during WOTCA 2026 in Guimar\~aes concerning an earlier version of this work.

In view of the construction of a transitive operator on $\ell^2$ in \cite{ClaudeISP}, we revised the manuscript with the assistance of the AI system Claude (Anthropic), which we used to restructure and shorten the exposition and proofs and to check the references against the sources. All mathematical content has been verified by the authors, who take full responsibility for it.

\end{document}